\documentclass[11pt]{amsart}
\usepackage[a4paper,margin=27mm]{geometry}
\usepackage[T1]{fontenc}
\usepackage[utf8]{inputenc}
\usepackage{amsmath,amssymb,amsthm,mathtools}
\usepackage{booktabs,array,enumitem,xcolor}
\usepackage[colorlinks=true,linkcolor=blue,citecolor=blue,urlcolor=blue]{hyperref}

\allowdisplaybreaks
\newtheorem{theorem}{Theorem}[section]
\newtheorem{proposition}[theorem]{Proposition}
\newtheorem{lemma}[theorem]{Lemma}
\newtheorem{corollary}[theorem]{Corollary}
\theoremstyle{definition}
\newtheorem{definition}[theorem]{Definition}
\newtheorem{example}[theorem]{Example}
\newtheorem{remark}[theorem]{Remark}
\numberwithin{equation}{section}
\newcommand{\g}{\mathfrak g}
\newcommand{\aaa}{\mathfrak a}
\newcommand{\nn}{\mathfrak n}
\newcommand{\zz}{\mathfrak z}
\newcommand{\R}{\mathbb R}
\newcommand{\Q}{\mathbb Q}
\newcommand{\Z}{\mathbb Z}
\DeclareMathOperator{\ad}{ad}
\DeclareMathOperator{\im}{im}
\DeclareMathOperator{\rank}{rank}
\DeclareMathOperator{\tr}{tr}
\DeclareMathOperator{\Int}{Int}
\DeclareMathOperator{\Span}{span}

\begin{document}

\title[A class of compact complex manifolds covered by Lie groups]{A class of compact complex manifolds covered by Lie groups}

\author{Kexiang Cao}
\address{Kexiang Cao. School of Mathematics and Statistics, Yangtze Normal University, Chongqing 408100, China}
\email{{caokx1214@qq.com}}

\author{Fangyang Zheng}
\address{Fangyang Zheng. School of Mathematical Sciences, Chongqing Normal University, Chongqing 401331, China}
\email{20190045@cqnu.edu.cn; franciszheng@yahoo.com} \thanks{The corresponding author Zheng is partially supported by National Natural Science Foundation of China
with the grant No.12471039 and 12626201.}


\begin{abstract}
Let $G$ be a simply-connected Lie group of real dimension $2n$ with a left-invariant complex structure $J$. Suppose that its Lie algebra $\g$ contains an abelian ideal $\aaa$ of real codimension two with non-abelian quotient.
We determine when $G$ admits a cocompact lattice without assuming that $J$ preserves $\aaa$.
A lattice forces the nilradical $\nn$ to be abelian or isomorphic to $\mathfrak h_3\oplus\R^{2n-4}$, where $\mathfrak h_3$ is the three-dimensional Heisenberg algebra.
In the latter case, we show that the arithmetic conditions on the diagonal blocks alone do not suffice for the existence of a lattice.
We show that a compact quotient has universal cover biholomorphic to $\mathbb C^n$ if $[\g,\nn]\subseteq\nn\cap J\nn$ and to $\mathbb H\times\mathbb C^{n-1}$ otherwise, where $\mathbb H$ is the upper half-plane.
In the degenerate case of Cao and Zheng, we prove that the universal cover is always $\mathbb C^3$ in real dimension six.
Among degenerate structures, compact quotients with universal cover $\mathbb H\times\mathbb C^{n-1}$ exist if and only if $n\ge4$.
We derive this sharp bound from the integral characteristic polynomial of the monodromy and construct an explicit lattice in real dimension eight.
\end{abstract}

\maketitle

\tableofcontents

\section{Introduction and statement of results}
Let $G$ be a simply-connected solvable Lie group and let $\Gamma\subset G$ be a discrete subgroup. If $\Gamma\backslash G$ is compact, then $\Gamma$ is called a cocompact lattice and the quotient is called a compact solvmanifold. The left-invariant complex structures and Hermitian metrics on $G$ induce corresponding structures on these quotients. Thus the existence of lattices is a basic issue in realizing geometric structures on Lie algebras as compact complex manifolds.

The existence of a compact quotient forces $G$ to be unimodular, that is, $\tr(\ad_X)=0$ for every $X$ in the Lie algebra $\g$ of $G$, see~\cite{Bock}. Being unimodular, however, does not in general suffice for the existence of a lattice. For simply-connected nilpotent Lie groups, Malcev's criterion identifies this problem with the existence of a rational structure on the Lie algebra, see Raghunathan~\cite{Ragh}. Hasegawa~\cite{Hasegawa} proved that a compact solvmanifold admits a K\"ahler structure only in one situation, namely when it is a finite quotient of a complex torus, and in fact the solvmanifold must also be a complex torus bundle over a complex torus. For lattices in low-dimensional solvable Lie groups we refer to Bock~\cite{Bock}. Andrada--Origlia~\cite{AO} employed a semidirect product construction in their work on Vaisman solvmanifolds. Our sufficiency arguments rely on its lattice preserving form, which is stated and proved in Lemma~\ref{lem:semidirect}, with the equality hypothesis discussed in Remark~\ref{rem:AOequality}.

For invariant structures, Fino--Paradiso~\cite{FPbal} carried out a study of balanced structures on almost abelian Lie algebras. They classified those admitting balanced structures in dimension six and verified the Fino--Vezzoni conjecture for compact almost abelian solvmanifolds carrying invariant complex structures. They further studied Hermitian structures on almost nilpotent Lie algebras with one-dimensional commutator in the nilradical~\cite{FP22}, and subsequently finished the classification of six-dimensional strongly unimodular almost nilpotent Lie algebras admitting complex structures~\cite{FP25}. Freibert--Swann employed the shear construction to classify $2$-step solvable SKT Lie algebras~\cite{FSshear}. Their follow-up paper~\cite{FScompat} settled the Fino--Vezzoni conjecture for compact $2$-step solvmanifolds whose invariant complex structures are of pure type or of dimension six. These findings also make clear that classifying special metrics algebraically and realizing compact quotients arithmetically are related but separate issues.

A natural way to generalize the almost abelian setting is to consider Lie algebras with an abelian ideal of codimension two. Guo--Zheng~\cite{GZ} investigated the Hermitian geometry of such algebras when the ideal is $J$-invariant, focusing in particular on Bismut K\"ahler-like and Bismut torsion-parallel structures. In the $J$-invariant case, Li--Zheng~\cite{LZ} confirmed the Fino--Vezzoni conjecture. Cao--Zheng~\cite{CZ} removed the $J$-invariance hypothesis, and confirmed the Fino--Vezzoni conjecture for every unimodular Lie algebra containing an abelian ideal of codimension two.

Let $\g$ be a unimodular Lie algebra of dimension $2n$, containing an abelian ideal $\aaa$ of codimension two. Denote by $G$ the simply-connected Lie group with Lie algebra $\g$. We ask when $G$ admits a cocompact lattice. If $\g/\aaa$ is abelian, then $[\g ,\g]\subset \aaa$ thus $\g$ is $2$-step solvable, in which case the Hermitian structures were extensively studied by Freibert and Swann. See Appendix \ref{app:abelianquotient} for a brief discussion on this case. So we will assume from now on that
\[ \g/\aaa \mbox{ is non-abelian}.
\]
Since the only $2$-dimensional non-abelian Lie algebra is not nilpotent, we know that $\g/\aaa$ is not nilpotent, hence $\g$ is not nilpotent. It is easy to see that $\g$ is solvable of step at most $3$, and its nilradical $\nn$ is equal to $\aaa + [\g ,\g] $ and has  codimension one in $\g$.

Now suppose that $J$ is a complex structure on $\g$, namely, a linear transformation on $\g$ satisfying $J^2=-I_{\g}$ and having vanishing Nijenhuis tensor $N_J$, defined in~\eqref{integrability}. Such $J$ can be divided into two subsets, depending on whether $J\aaa \neq \aaa$ or $J\aaa = \aaa$. The former was studied by Cao and Zheng in \cite{CZ}, while the latter was simpler and was analyzed by Guo and Zheng earlier in \cite{GZ}.

First let us consider the $J\aaa \neq \aaa$ case. Let $\g$ be a unimodular Lie algebra  with an abelian ideal $\aaa$ of codimension two and a complex structure $J$ such that
\begin{equation}\label{eq:standing}
   J\aaa\ne\aaa ~\text{and}~ \g/\aaa\text{ is non-abelian}.
\end{equation}
This case is covered in the main part of~\cite{CZ}. We want to know for which of these Lie algebras the corresponding Lie groups will admit compact quotients by lattices. Write $W=\aaa\cap J\aaa$, and choose $x,y\in\aaa$ such that $Z=Jx$ belongs to $\aaa+[\g,\g]:=\nn$, whereas $S=Jy$ does not, and
\[
 [Z,S]=\sigma Z+w,\qquad \sigma\ne0,\quad w\in W.
\]
For $u\in\aaa$, write $\bar u=u+W$ for the image element in the quotient $\aaa/W$.  Choose the adapted basis of Section~\ref{sec:structure}, so that $\bar x$, $\bar y$ form a basis of $\aaa/W$. Write $T=\ad_Z|_{\aaa}$ and $C=\ad_S|_{\aaa}$. In this basis, their induced maps satisfy
\[
 \overline{Tx}=a\bar x+b\bar y,\qquad
 \overline{Ty}=c\bar x-a\bar y,\qquad
 \overline{Cy}=\kappa\bar x+\delta\bar y.
\]
where $a,b,c,\kappa,\delta\in\R$. In particular, $c$ is the coefficient of $\bar x$ in $\overline{[Jx,y]}$, and $\delta$ is the coefficient of $\bar y$ in $\overline{[Jy,y]}$. Following~\cite{CZ}, the {\bf generic} case has $b\ne0$, the {\bf half-generic} case has $b=0$ and $c\ne0$, while  the {\bf degenerate} case has $b=c=0$.

\begin{theorem}\label{thm:mainrank}
Let $\g$ be a unimodular Lie algebra of real dimension $2n$, let $J$ be a complex structure on $\g$, and let $\aaa$ be an abelian ideal of codimension two satisfying~\eqref{eq:standing}. Let $G$ be the simply-connected Lie group with Lie algebra $\g$. If $G$ admits a cocompact lattice, then $\rank T\le1$, and the codimension one nilradical $\nn = \aaa + [\g,\g]$ of $\g$ is
\[
 \text{either} \quad \R^{2n-1}
 \quad\text{or}\quad  \mathfrak h_3\oplus\R^{2n-4},
\]
where \(\mathfrak h_3\) denotes the three-dimensional real Heisenberg Lie algebra. Moreover, the generic case is impossible. In the half-generic case $c=\sigma$, and in the degenerate case $T=0$.
\end{theorem}

In the half-generic case, Proposition~\ref{prop:generic} shows that the existence of a lattice forces $\rank T=1$ and $c=\sigma$. Under these two conditions, Proposition~\ref{prop:halfnormal} gives a real basis in which the nonzero brackets are
\begin{equation}\label{eq:introhalf1}
 [Z,y]=\sigma x,\quad [S,Z]=-\sigma Z,\quad
 [S,y]=\sigma y+s,\quad [S,u]=Lu,\quad u\in W,
\end{equation}
where $s\in W$, $L=C|_W$ with $C=\ad_S|_{\aaa}$,  $LJ|_W=J|_W L$, and $\tr_{\R}L=0$. In this case we have a complete arithmetic criterion:

\begin{theorem}\label{thm:mainhalf}
Let $\g$ be unimodular of real dimension $2n$, let $G$ be its simply-connected Lie group, and let $J$ and $\aaa$ satisfy~\eqref{eq:standing} as in Theorem~\ref{thm:mainrank}. Suppose that $J$ is half-generic, $\rank T=1$ and $c=\sigma$. In the normal form~\eqref{eq:introhalf1}, $G$ admits a cocompact lattice if and only if there exist $t_0\in\R\setminus\{0\}$ and, for $n>2$, a matrix $P\in\mathrm{GL}(2n-4,\R)$ such that
\[
 s\in\im(L-\sigma I), \qquad 2\cosh(\sigma t_0)\in\Z,\qquad
 P^{-1}e^{t_0L}P\in\mathrm{SL}(2n-4,\Z),
\]
where the matrix condition is omitted when $n=2$.
\end{theorem}

Even when both diagonal blocks preserve lattices at $t_0$, the extension can obstruct the existence of a lattice in $G$. In fact, replacing $y$ by $y+u$ with $u\in W$ changes $s$ by $(L-\sigma I_W)u$. Thus for this choice of quotient generator the obstruction to an eigenvector lift is the class
\[
 [s]\in W/(L-\sigma I_W)W.
\]
Lemma~\ref{lem:shear} explains why a lattice forces this class to vanish. Example~\ref{ex:resonance} shows that the two arithmetic conditions alone do not suffice.

In the degenerate case a lattice forces $T=0$, so the almost abelian criterion applies to the matrix in~\eqref{eq:degD}. When $J\aaa=\aaa$, Proposition~\ref{prop:invstructure} gives $\rank A\le1$ for a group admitting a lattice, where $A$ is defined in~\eqref{eq:invdata}. Corollary~\ref{cor:invzero} and Theorem~\ref{thm:invone} treat ranks zero and one, respectively. Proposition~\ref{prop:changeideal} explains how the pair $(\g,J)$ can occur in both rank-one cases for different choices of the ideal.

The proofs use Malcev's rationality criterion and Mostow's nilradical lattice theorem. For $\rank T\ge2$, Ghorbel's results~\cite{Ghorbel11} imply that $\aaa$ is rational. The action on $\nn/\aaa$ then rules out a lattice. In rank one the two image conditions $s\in\im(L-\sigma I_W)$ and $w\in\im(L+\sigma I_H)$ correspond under the change of ideal. For an abelian nilradical we use Bock's criterion~\cite{Bock} in the form of Corollary~\ref{cor:aa}.

Kasuya~\cite{KasuyaOT} realized the manifolds of Oeljeklaus and Toma~\cite{OTappendix} as solvmanifolds. Kanda~\cite{KandaOT} proved that if a unimodular group $\R^s\ltimes\R^m$, with $s=1$ or $2$, admits a lattice and a left-invariant non-Vaisman locally conformally K\"ahler metric, then $m=s+2$ and the group is associated with an Oeljeklaus--Toma manifold of type $(s,1)$. Our lattice criteria impose no such metric condition. In Appendix~\ref{app:abelianquotient} we use the case $(2,1)$ to show why the hypothesis on $\g/\aaa$ in Theorem~\ref{thm:complexcover} is essential.

The description of the universal cover can be stated without choosing an adapted basis. Write $\mathbb H=\{z\in\mathbb C:\operatorname{Im}z>0\}$.
\begin{theorem}\label{thm:complexcover}
Let $G$ be a simply-connected Lie group of real dimension $2n$ with a left-invariant complex structure $J$ and a cocompact lattice $\Gamma$. Suppose that its Lie algebra $\g$ contains an abelian ideal $\aaa$ of real codimension two with $\g/\aaa$ non-abelian. Set
\[
 M=\Gamma\backslash G,\qquad \nn=\aaa+[\g,\g],\qquad V=\nn\cap J\nn.
\]
Then $V$ is an abelian ideal and the projection from $G$ onto $G/\exp V$ is holomorphically trivial with fiber $\mathbb C^{n-1}$. In particular,
\[
\widetilde M\simeq_{\mathrm{hol}}
\begin{cases}
 \mathbb C^n,&[\g,\nn]\subseteq V,\\
 \mathbb H\times\mathbb C^{n-1},&[\g,\nn]\not\subseteq V.
\end{cases}
\]
The first case holds if and only if $J\aaa\ne\aaa$, $J$ is degenerate with respect to $\aaa$ and $\delta=0$.
\end{theorem}

Here $\nn$ is the nilradical. In the degenerate case, $\ad_S$ induces multiplication by $\delta$ on the real line $\nn/V$. Thus the vanishing of $\delta$ is independent of the adapted basis. Our next main result determines exactly which dimensions allow this action to be nonzero on a group admitting a lattice.

\begin{theorem}\label{thm:sharp8}
Let $G$, $J$, $\aaa$ and $\Gamma$ be as in Theorem~\ref{thm:complexcover}. Suppose that $J\aaa\ne\aaa$ and that $J$ is degenerate with respect to $\aaa$. If $\delta\ne0$, then
\[
  \dim_{\R}G\ge 8.
\]
Conversely, for every $n\ge4$ there exist such $G$, $J$, $\aaa$ and $\Gamma$ with $\dim_{\R}G=2n$ and $\delta\ne0$. Equivalently, eight is the least real dimension of a compact quotient in this class with universal cover biholomorphic to $\mathbb H\times\mathbb C^{n-1}$.
\end{theorem}

The role of the lattice in Theorem~\ref{thm:sharp8} can be seen by comparing two multiplicity conditions. Fino and Paradiso~\cite{FPGK} classified the non-nilpotent almost abelian Lie algebras admitting complex structures in dimension six. In arbitrary dimension, Arroyo-Barberis-Diaz-Godoy-Hern\'andez~\cite{ABDGHeig} showed that the defining derivation of such an algebra has a unique \emph{real} eigenvalue of odd multiplicity. By Theorem~\ref{thm:mainrank}, the degenerate case with a lattice is almost abelian, and this eigenvalue is $\delta$. For a lattice period $t_0\ne0$, the corresponding eigenvalue of the monodromy is $e^{t_0\delta}$. Lemma~6.1(i) of Andrada and Barberis~\cite{ABJordan} forces this positive eigenvalue to equal one if it is the only root of odd multiplicity \emph{over $\mathbb C$}. In their Proposition~6.2 a hypercomplex structure supplies the extra parity condition on the non-real roots.

In our setting the non-abelian quotient and degeneracy force a repeated eigenvalue $e^{-\sigma t_0}\ne1$. By the argument of Andrada, del Barco and Moroianu~\cite{ABMLCP}, its minimal polynomial has degree at least two and its square divides the characteristic polynomial. This excludes real dimension four (Corollary~\ref{cor:dim4}). In real dimension six it leaves a linear factor, forcing $\delta=0$ (Proposition~\ref{prop:deg6}). In real dimension eight a cubic factor can remain. We realize this possibility by combining the torus automorphism of Fino, Grantcharov and Verbitsky~\cite{FGVsusp} with the Inoue surface monodromy of Andrada and Origlia~\cite{AO18} and specifying a codimension-two ideal with non-abelian quotient.

The table below lists the cases compatible with a lattice. The rank is taken on the chosen abelian ideal. The last column gives the criterion for $\widetilde{M}\simeq_{\rm hol}\mathbb C^n$.
\begingroup\setlength{\arraycolsep}{3pt}
\[
\begin{array}{llll}
\toprule
\text{Ideal and case}&\text{necessary conditions}&\text{lattice criterion}&
\widetilde{M}\simeq_{\rm hol}\mathbb C^n\\
\midrule
J\aaa\ne\aaa,\ \text{half-generic}&\rank T=1,\ c=\sigma &
\text{Theorem~\ref{thm:mainhalf}}&\text{no}\\
J\aaa\ne\aaa,\ \text{degenerate}&T=0&
\text{Corollary~\ref{cor:aa}}&\delta=0\\
J\aaa=\aaa&A=0&\text{Corollary~\ref{cor:invzero}}&\text{no}\\
J\aaa=\aaa&\rank A=1&\text{Theorem~\ref{thm:invone}}&\text{no}\\
\bottomrule
\end{array}
\]
\endgroup
In the last two rows $A$ is the action on $\aaa$ of a lift of a generator of the one-dimensional real Lie algebra $[\g/\aaa,\g/\aaa]$, as defined in~\eqref{eq:invdata}. The generic case is excluded by Theorem~\ref{thm:mainrank}. In the three cases with a negative answer in the last column, Theorem~\ref{thm:complexcover} identifies $\widetilde M$ with $\mathbb H\times\mathbb C^{n-1}$ by trivializing the quotient projection as a holomorphic affine bundle.

In Sections~\ref{sec:prelim} and~\ref{sec:structure} we collect the lattice criteria and describe the nilradical. We will prove Theorems~\ref{thm:mainrank}, \ref{thm:mainhalf} and~\ref{thm:sharp8} in Section~\ref{sec:mainproofs} and treat $J\aaa=\aaa$ in Section~\ref{sec:jinvariant}. Section~\ref{sec:topology} proves Theorem~\ref{thm:complexcover} and computes Betti numbers from the monodromy. Section~\ref{sec:examples} illustrates the lattice obstructions and gives an explicit lattice basis for the eight-dimensional example attaining the bound in Theorem~\ref{thm:sharp8}. Appendix~\ref{app:abelianquotient} treats the abelian quotient.

\section{Preliminaries on Hermitian Lie algebras and lattices}\label{sec:prelim}

We use the conventions of~\cite{GZ,VYZ}. A left-invariant complex structure on $G$ is determined by an endomorphism $J$ of $\g$ with $J^2=-I$ satisfying
\begin{equation} \label{integrability}
N_J(x,y):=[Jx,Jy]-[x,y]-J[Jx,y]-J[x,Jy]=0, \ \ \ \ \ \forall \ x,y \in {\mathfrak g}.
\end{equation}
For $M=\Gamma\backslash G$ compact, $G$ is unimodular, so $\tr(\ad_X)=0$ for all $X\in\g$. We call $\g$ almost abelian if it has an abelian ideal of codimension one, and almost nilpotent if its nilradical has codimension one. For a simply-connected nilpotent Lie group $N$, the exponential map $\exp:\nn\to N$ is a diffeomorphism.

\begin{definition}
Given a Lie algebra $\nn$, a rational structure is a $\Q$-Lie algebra $\nn_{\Q}\subset\nn$ such that the natural map $\nn_{\Q}\otimes_{\Q}\R\to\nn$, $X\otimes t\mapsto tX$, is an isomorphism.
A subspace $V\subset\nn$ is called rational if $V=(V\cap\nn_{\Q})\otimes_{\Q}\R$.
\end{definition}

The following classical results are recalled in the formulation needed here.
\begin{proposition}\cite{Bock,Ragh}\label{prop:standard}
\begin{enumerate}[label=\textup{(\roman*)}]
\item A simply-connected nilpotent Lie group $N$ admits a lattice if and only if its Lie algebra $\nn$ admits a rational structure.
\item If $\Lambda\subset N$ is a lattice, then $\nn_{\Q}=\Span_{\Q}(\log\Lambda)$ defines a rational structure. The center, the commutator, and the terms of the lower central series are rational subspaces; the corresponding intersections with subgroups and the corresponding quotients carry induced lattices.
\item If $\,\Gamma$ is a lattice in a simply-connected solvable Lie group $G$ with nilradical $N$, then $\Gamma\cap N$ is a lattice in $N$. If $G/N\simeq\R$, then $\exists~ t_{0}\neq 0$ such that $\pi(\Gamma)= t_{0}\Z$, here $\pi:G\rightarrow G/N$ is the natural quotient map.
\end{enumerate}
\end{proposition}
\begin{remark}
For (ii), the center is the solution space of rational linear equations, and the commutator is the image of a rational bracket map. In general, a rational ideal gives rise to a subgroup whose intersection with the lattice is again a lattice, and the quotient carries an induced lattice as well. In particular, the subspaces used below are shown to be rational by a separate argument, since an arbitrary real invariant subspace need not be rational.
\end{remark}

Let $G=\R\ltimes_{\phi}N$ be simply-connected and solvable with nilradical $N$ and $\phi:\mathbb{R}\rightarrow Aut(N)$ satisfying $d\phi(t)=e^{tD}$, where $\ltimes_{\phi}$ denotes the semidirect product, and $d\phi(t)$ denotes the differential of $\phi(t)$ at the identity element. By Proposition~\ref{prop:standard}, if $G$ admits a lattice, then there are $t_0\ne0$, $n_0\in N$, and a lattice $\Lambda \subset N$ such that
\begin{equation}\label{eq:inner}
 \bigl(\Int(n_0)\circ\phi(t_0)\bigr)(\Lambda)=\Lambda,
\end{equation}
where $\Lambda=\Gamma\cap N$ and $\Int(n_0)(h)=n_0hn_0^{-1}$ for $h\in N$. In fact, choose $t_0$ generating the projected lattice and lift it to $\gamma=n_0(t_0,e)\in\Gamma$. Conjugation by $\gamma$ preserves $\Lambda$ and restricts to $\Int(n_0)\circ\phi(t_0)$ on $N$. Recall that for $g\in N$ the adjoint map is defined as the differential $\mathrm{Ad}_g=(d\Int(g))_e$ of the inner automorphism $\Int(g)(h)=ghg^{-1}$, $h\in N$. For $g=\exp X$ with $X\in\nn$, we have $\mathrm{Ad}_g=\exp(\ad_X)$. Write $\nn^0=\nn$, $\nn^{j+1}=[\nn,\nn^j]$, and $\mathfrak z(\nn)$ is the centre. For any $X\in\nn$, since $[X,\nn^j]\subset\nn^{j+1}$ and $[X,\mathfrak z(\nn)]=0$, we have
\[
 \mathrm{Ad}_g|_{\mathfrak z(\nn)}=I,\qquad
 \overline{\mathrm{Ad}}_g|_{\nn^j/\nn^{j+1}}=I\quad(j\ge0),
\]
where $\overline{\mathrm{Ad}}_g$ denotes the linear automorphism induced by $\mathrm{Ad}_g$ on $\nn^j/\nn^{j+1}$. Thus the inner factor in~\eqref{eq:inner} acts trivially on the center and on each of these quotients (cf. \cite[Corollary~4.5]{Bock}).

We use a lattice-preserving version of the criterion of Andrada and Origlia~\cite[Lemma~6.1]{AO}. We include the proof to make the hypothesis explicit.
\begin{lemma}\label{lem:semidirect}
If $\Lambda$ is a lattice in $N$ and $\phi(t_0)(\Lambda)=\Lambda$ for some $t_0\ne0$, then $t_0\Z\ltimes_{\phi}\Lambda$ is a lattice in $G=\R\ltimes_{\phi}N$.
\end{lemma}
\begin{proof}
Equality $\phi(t_0)\Lambda=\Lambda$ makes every integer power of $\phi(t_0)$ an automorphism of $\Lambda$, so the indicated semidirect product is a subgroup. It is discrete in $\R\times N$. Left multiplication by an element of $t_0\Z$ reduces the first coordinate to $[0,|t_0|]$. Left multiplication by an element of $\Lambda$ then reduces the second coordinate to a compact set of representatives for $\Lambda\backslash N$.
\end{proof}

\begin{remark}\label{rem:AOequality}
Andrada and Origlia~\cite[Lemma~6.1]{AO} assume $\phi(t_0)(\Lambda)\subset\Lambda$. We require equality to ensure invariance under negative powers. For instance, if $N=\R$, $\Lambda=\Z$ and $\phi(t)x=2^tx$, then $\phi(1)\Z\subsetneq\Z$ but $\phi(-1)\Z\not\subset\Z$.
\end{remark}

For the following criterion see Andrada and Origlia~\cite[Proposition~2.3]{AO18} and Bock~\cite[Corollary~4.5 and Theorem~4.6]{Bock}. Necessity is also the special case of a result of Kanda~\cite[Proposition~2.6]{KandaOT} for a one-dimensional base.
\begin{corollary}\cite{AO18,Bock}\label{cor:aa}
Let $G=\R\ltimes_{e^{tD}}\R^m$ with nilradical $\R^m$. Then $G$ admits a lattice if and only if there are $t_0\ne0$ and $P\in\mathrm{GL}(m,\R)$ such that
\[
 P^{-1}e^{t_0D}P\in\mathrm{SL}(m,\Z).
\]
\end{corollary}
\begin{proof}
If a lattice exists, \eqref{eq:inner} gives an automorphism of the fiber lattice. Inner automorphisms of $\R^m$ are trivial. In a lattice basis the matrix of $e^{t_0D}$ is therefore integral with determinant $\pm1$. Its determinant $e^{t_0\tr D}$ is positive. Conversely, the displayed matrix condition gives $e^{t_0D}P\Z^m=P\Z^m$, so Lemma~\ref{lem:semidirect} applies.
\end{proof}

\begin{lemma}\label{juzhenmiling}
Suppose $A$ and $B$ are two real or complex $n\times n$ matrices satisfying $[A,B]=c A$ for some constant $c\neq 0$. Then $A$ must be nilpotent.
\end{lemma}

\begin{lemma}[For \textup{(i)}, see~\cite{ABDGHeig}]\label{lem:parity}
Let \(V\) be a finite-dimensional real vector space, let \(J\) be a complex structure on \(V\), and let \(F\in\mathrm{GL}(V)\) satisfy \(FJ=JF\). Write \(m_F(\lambda)\) for the multiplicity of \(\lambda\) in the characteristic polynomial of the real map $F$. Then
\begin{enumerate}[label=\textup{(\roman*)}]
\item every eigenvalue \(\lambda\in\mathbb{R}\) of \(F\) has even algebraic multiplicity \(m_F(\lambda)\);
\item if \(\overline{\mu}=\lambda \), where \(\lambda\in\mathbb{C}\), then \(m_F(\lambda)=m_F(\mu)\).
\end{enumerate}
\end{lemma}

\begin{proof}
Complexify $V$ and split it into the $i$- and $-i$-eigenspaces of $J$. Since $FJ=JF$, the complexification of $F$ preserves both spaces. In conjugate bases its two blocks are $B$ and $\overline B$. Thus
\[
 \chi_F(z)=\det(zI-B)\det(zI-\overline B).
\]
For a real root the two factors have equal multiplicities, so their sum is even. For a non-real root, conjugation interchanges the factors and preserves the total multiplicity.
\end{proof}

\begin{lemma}\label{lem:shear}
Let \(E\) have a rational structure, \(F\) be a rational automorphism, and  \(W\subset E\) be a rational \(F\)-invariant subspace. Suppose that \(\dim(E/W)=2\) and the induced action has characteristic polynomial
\[
p(z)=z^2-mz+1,\qquad m\in\mathbb{Z},\quad m>2.
\]
Denote the two roots by \(\lambda_-,\lambda_+\), we have
\[
p(z)=(z-\lambda_-)(z-\lambda_+),\qquad \lambda_-\lambda_+=1,\quad \lambda_-+\lambda_+=m.
\]
If there exists \(v\in E\) with \(Fv=\lambda_-v\) and \(\pi(v)\neq0\), then there exists \(w\in E\) with \(Fw=\lambda_+w\) and \(\pi(w)\neq0\), where $\pi:E\rightarrow E/W$ is the quotient map.
\end{lemma}
\begin{proof}
Let \(H=\ker p(F)\). Since \(p(F)\) has a rational matrix in a rational
basis of \(E\), its kernel has a basis of rational vectors. We have
\(v\in H\) and \(\pi(v)\ne0\), so some rational basis vector \(u\) of
\(H\) satisfies \(\pi(u)\ne0\). Set
\[
 w=(F-\lambda_- I)u.
\]
Then \((F-\lambda_+ I)w=p(F)u=0\).

It remains to show that \(\pi(w)\ne0\). Otherwise the rational vector
\(q=\pi(u)\ne0\) would satisfy \(\bar Fq=\lambda_-q\), where \(\bar F\)
is the map induced by \(F\) on \(E/W\). In a rational basis of \(E/W\),
choose an index \(j\) with \(q_j\ne0\). Since \(\bar F\) is rational,
\(\lambda_-=(\bar Fq)_j/q_j\) would be rational. But the only possible
rational roots of the monic polynomial \(z^2-mz+1\) are \(1\) and \(-1\),
and neither is a root for \(m>2\). Thus \(\pi(w)\ne0\).
\end{proof}

\vspace{0.5cm}

\section{Structure equations and the nilradical}\label{sec:structure}

Let $\mathfrak{g}$ be a unimodular Lie algebra of real dimension $2n$ satisfying (\ref{eq:standing}). By~\cite[Lemma 3]{CZ}, $W=\mathfrak{a}\cap J\mathfrak{a}$ is an ideal. Write $\mathfrak{a'}=\mathfrak{a}+[\mathfrak{g},\mathfrak{g}]$ and $\mathfrak b=\mathfrak{a}\cap J\mathfrak{a'}$. Put $x\in\mathfrak b\setminus W$ and $y\in\aaa\setminus\mathfrak b$ such that $\aaa=W\oplus\Span\{x,y\}$, and let $Z=Jx$, $S=Jy$. Write $T=\ad_Z|_{\aaa}$, $C=\ad_S|_{\aaa}$, and $L=C|_W$. The structure equations \cite[(12)--(15)]{CZ} take the form
\begin{equation}\label{eq:brackets}
\begin{aligned}
 Tx&=ax+by+p,& Ty&=cx-ay+q,\\
 Cx&=(c-\sigma)x-ay+r,& Cy&=\kappa x+\delta y+s_0,
\end{aligned}
\end{equation}
Here $p,q,r,s_0\in W$ are the $W$-components of $Tx,Ty,Cx,Cy$, respectively. The scalars $\kappa,\delta$ are denoted by $c',d'$ in~\cite[equation (12)]{CZ}. Integrability~\eqref{integrability} gives both the $Z$- and $W$-components of the bracket
\begin{equation}\label{eq:w}
 [Z,S]=\sigma Z+J(q-r),
\end{equation}
and by~\cite[equations~(14)--(15)]{CZ} we have
\begin{equation}\label{eq:coeff}
 a^2+bc=0,\quad
 b\kappa=-a(c+\sigma),\quad
 b\delta=a^2-2b\sigma,\quad
 2a\kappa+c\delta=c^2.
\end{equation}
We follow the terminology of \cite[Definition (types of $J$) and Lemma 5]{CZ}: $J$ is {\bf generic} if $b\ne0$, in which case $c, \kappa$, $\delta$ can be expressed in terms of $a$, $b$ and $\sigma$; $J$ is {\bf half-generic} if $b=0$ but $c\ne0$, in which case we have $a=0$ and $\delta=c$ while $\kappa$ is free; and $J$ is called {\bf degenerate} if $b=c=0$, in which case we have $a=0$ while both $\kappa$ and $\delta$ are free.

By $[x,y]=0$ and the Nijenhuis identity, we have
\[
 [Jx,Jy]=J\bigl([Jx,y]-[Jy,x]\bigr).
\]
Substituting~\eqref{eq:brackets} proves the formula \eqref{eq:w}. Similarly, we have
\begin{equation}\label{eq:complexlinear}
 T(Ju)=JTu,\qquad C(Ju)=JCu,\qquad \forall \,u\in W.
\end{equation}
In particular, $L=C|_W$ is complex linear. The following proposition provides a description of the nilradical derived from these equations.

\begin{proposition}[Lattices in $N$, see \cite{Ghorbel11}]\label{prop:nilradical}
We have $[C,T]=-\sigma T$, the operator $T$ is nilpotent, and $\nn=\R Z\oplus\aaa=\aaa+[\g,\g]$ is the nilradical of $\g$. The corresponding nilpotent group $N$ always admits a lattice.
\end{proposition}
\begin{proof}
Since $\aaa$ is abelian, the Jacobi identity gives
\[
 [C,T]=\ad_{[S,Z]}|_{\aaa}=-\sigma T.
\]
By Lemma~\ref{juzhenmiling}, $T$ is nilpotent. Moreover,
\[
 [\nn,\nn]=T\aaa,\qquad [\nn,T^j\aaa]=T^{j+1}\aaa,
\]
so $\nn$ is a nilpotent ideal. Given any $U\notin\nn$, the adjoint action of $U$ on $\mathfrak{g}/\mathfrak{a}$ admits a nonzero eigenvalue; consequently, $U$ is not in the nilradical. This proves maximality. If $T=0$, then $N$ is abelian and has a lattice. Otherwise the existence of a lattice in $N$ follows from Ghorbel~\cite[Propositions~5 and~6]{Ghorbel11}, since $\aaa$ is an abelian ideal of codimension one in $\nn$. We recall the Jordan basis argument. Choose a nilpotent Jordan basis \(\{e_1,\dots,e_r\}\) of \(T\) in \(\aaa\). According to the Jordan blocks, we have
\[
Te_i=e_{i-1}\quad\text{or}\quad Te_i=0.
\]
All brackets in \(\nn\) are determined by \([\aaa,\aaa]=0\) and
\[
[Z,u]=Tu,\qquad Z\notin\aaa,\ u\in\aaa,
\]
hence
\[
c_{ij}^k\in\{-1,0,1\}.
\]
Therefore \(\nn\) has a rational structure
\[
\nn_{\Q}:=\operatorname{span}_{\Q}\{Z,e_1,\dots,e_r\},
\]
so Proposition~\ref{prop:standard}(i) gives a lattice in \(N\).
\end{proof}

Write $D=\ad_S|_{\nn}$ relative to $\nn=\R Z\oplus\aaa$,
\begin{equation}\label{eq:Dgeneral}
 D=\begin{pmatrix}-\sigma&0\\-J(q-r)&C\end{pmatrix},
 \qquad \tr C=\sigma.
\end{equation}
The last equality follows from unimodularity. To extend a lattice $\Lambda\subset N$ by the split construction, one must also find $t_0\ne0$ with $e^{t_0D}\Lambda=\Lambda$ in exponential coordinates.

\vspace{0.5cm}

\section[Proofs of Theorems~\ref*{thm:mainrank}, \ref*{thm:mainhalf} and~\ref*{thm:sharp8}]{Proofs of Theorems~\ref*{thm:mainrank}, \ref*{thm:mainhalf} and~\ref*{thm:sharp8}}\label{sec:mainproofs}

We retain the assumptions and notation of Section~\ref{sec:structure}, in particular~\eqref{eq:standing}. We first establish the rank restriction and exclude the generic case. We then prove Theorem~\ref{thm:mainhalf} in the half-generic case and complete the proof of Theorem~\ref{thm:mainrank} by excluding rank one in the degenerate case. Finally, we use the remaining case $T=0$ to prove Theorem~\ref{thm:sharp8}.

\vspace{0.3cm}

\noindent\textbf{Step 1. The rank restriction and the generic case}

\vspace{0.1cm}

The following rationality statement follows from Ghorbel~\cite[Propositions~7 and~8]{Ghorbel11}. Indeed, every rational structure on $\nn$ is realized by a lattice in $N$ by the Mal'cev correspondence (see Hamrouni~\cite[p.~3]{Ham08}). Ghorbel gives a rational abelian ideal of codimension one for this lattice. Such an ideal is unique since $\dim[\nn,\nn]=\rank T\ge2$ excludes the direct sum of the three-dimensional Heisenberg algebra and an abelian algebra. See also Andrada and Origlia~\cite[Remark 2.2]{AO18} for uniqueness and Andrada-Arroyo-Barberis-Rollenske-Wehler~\cite[Remark 3.1]{AABRW} for rationality in the even-dimensional setting. We give a direct proof by contraction.

\begin{lemma}\cite{Ghorbel11,Ham08}\label{lem:rationala}
If $\rank T\ge2$, then $\aaa$ is rational with respect to every rational structure on $\mathfrak{n}$.
\end{lemma}
\begin{proof}
Since \(T=\ad_Z|_{\aaa}\ne 0\) has rank $r\geq 2$, write $\zz=\ker T\subset\aaa$ and $V=\nn/\zz$, $U=\aaa/\zz$, then we have $\dim V=r+1$, $\dim U=r$. The Lie bracket induces a surjective map
\[
\beta:\Lambda^2V\rightarrow[\nn,\nn].
\]
Writing \(V=\R\bar Z\oplus U\), we have that \(\beta\) is an isomorphism on \(\bar Z\wedge U\) and vanishes on \(\Lambda^2U\). Hence
\[
\ker\beta=\Lambda^2U.
\]
Since the center $\mathfrak{z}$ and commutator \([\nn,\nn]\) are rational, \(V\), \(\beta\), and \(\ker\beta\) are defined over \(\Q\). For \(K\subset\Lambda^2V\), define
\[
\operatorname{supp}(K):=\operatorname{span}\{\iota_\ell\xi\mid \ell\in V^*,\ \xi\in K\} \subset V,
\]
where $\iota$ stands for the contraction. Because \(\dim U\ge 2\), we have \(\operatorname{supp}(\Lambda^2U)=U\). Since contraction is defined over \(\Q\), \(U\) is rational, hence $\mathfrak{a}=\pi^{-1}(U)\subset\mathfrak{n}$ is rational, where $\pi:\mathfrak{n}\rightarrow\mathfrak{n}/\mathfrak{z}$ is the quotient map.
\end{proof}

\begin{proposition}\label{prop:rank}
If $G$ admits a lattice, then $\rank T\le1$.
\end{proposition}
\begin{proof}
Assume that \(\rank T\ge 2\), and set
\[
\Lambda=\Gamma\cap N.
\]
By Lemma~\ref{lem:rationala}, \(\aaa\) is rational for the structure induced by \(\Lambda\). By~\eqref{eq:inner}, an outer generator of the lattice must preserve the induced one-dimensional lattice in \(\nn/\aaa\). Now
\[
\operatorname{Inn}(\nn)|_{\nn/\aaa}=\mathrm{id}_{\nn/\aaa},
\qquad
e^{t_0D}|_{\nn/\aaa}=e^{-\sigma t_0}\,\mathrm{id}_{\nn/\aaa}.
\]
Since a positive automorphism of a one-dimensional lattice is the identity, $e^{-\sigma t_0}=1$. This contradicts $\sigma t_0\ne0$.
\end{proof}

\begin{corollary}\label{cor:niltypes}
Suppose that \(G\) admits a lattice. Then \(T|_W=0\), and the nilradical is given by
\[
\nn\simeq
\begin{cases}
\R^{2n-1}, & \rank_{\R}T=0,\\
\mathfrak h_3\oplus\R^{2n-4}, & \rank_{\R}T=1,
\end{cases}
\]
where \(\mathfrak h_3\) denotes the three-dimensional real Heisenberg Lie algebra.
\end{corollary}
\begin{proof}
By Proposition~\ref{prop:rank}, \(\rank_{\R}T\leq1\).
Equation~\eqref{eq:complexlinear} implies that \(T(W)\) is \(J\)-invariant,
so its real dimension is even. Since \(T(W)\subseteq\im T\), this gives \(T(W)=0\).

By Proposition~\ref{prop:nilradical}, \(\nn=\R Z\oplus\aaa\) and \(T\) is nilpotent.
The ideal \(\aaa\) is abelian, and \([Z,u]=Tu\) for every \(u\in\aaa\).
If \(T=0\), all brackets in \(\nn\) vanish, giving the first case.

Suppose \(\rank_{\R}T=1\). Choose \(u\in\aaa\) with \(v=Tu\ne0\).
Then \(\im T=\R v\). The restriction of \(T\) to \(\R v\) is nilpotent,
so \(Tv=0\). Choose a complement \(H\) of \(\R v\) in \(\ker T\).
Since \(\ker T\) has codimension one in \(\aaa\) and \(u\notin\ker T\),
\[
\nn=\operatorname{span}_{\R}\{Z,u,v\}\oplus H.
\]
In the first summand the only nonzero bracket between the displayed
basis vectors, up to skew-symmetry, is \([Z,u]=v\). Thus this summand
is isomorphic to \(\mathfrak h_3\). Every element of \(H\) commutes with
\(Z\) because \(H\subseteq\ker T\), and with \(\aaa\) because \(\aaa\)
is abelian. Hence \(H\) is central, and \(\dim_{\R}H=(2n-1)-3=2n-4\).
\end{proof}

The next lemma also follows from strong unimodularity, a necessary condition for the existence of a lattice (see Fino and Paradiso~\cite{FP25}). Indeed, $[\nn,\nn]=\im T$ is a central line in $\nn$, so $[\nn,[\nn,\nn]]=0$. Strong unimodularity gives trace zero on this one-dimensional quotient, whence $D|_{\im T}=0$. We include the direct lattice argument.

\begin{lemma}\cite{FP25}\label{lem:derivedzero}
If $\rank T=1$ and $G$ admits a lattice, then $D|_{\im T}=0$.
\end{lemma}
\begin{proof}
Since $\im T=[\nn,\nn]$ is a rational central ideal, and $\Lambda\cap[N,N]$ is a one-dimensional lattice, inner automorphisms act trivially on it. Therefore, if $D|_{\im T}=\mu I$, then \(e^{t_0\mu}\) must be a positive automorphism of a one-dimensional lattice. Hence $e^{t_0\mu}=1 ~\text{and} ~\mu=0$.
\end{proof}

\begin{proposition}\label{prop:generic}
In the generic case, $G$ admits no lattice. In the half-generic case, if $G$ admits a lattice, then $\rank T=1$ and $c=\sigma$.
\end{proposition}
\begin{proof}
In the generic case,
\[
b\ne0\;\Longrightarrow\;T\ne0.
\]
By Proposition~\ref{prop:rank}, only the rank $1$ case remains. Then
\[
\im T=\langle Tx\rangle,
\qquad
0\ne\pi(Tx)=ax+by\in\aaa/W,\qquad \text{here}~\pi:\aaa\rightarrow\aaa/W.
\]
By~\eqref{eq:coeff},
\[
\kappa=-\frac ab(c+\sigma),\qquad
\delta=-c-2\sigma.
\]
A direct calculation yields
\[
C(ax+by)\equiv-2\sigma(ax+by)\pmod W.
\]
Since \(\im T\) is a \(C\)-invariant subspace with nonzero projection to \(\aaa/W\),
\[
D|_{\im T}=-2\sigma I,
\]
which contradicts Lemma~\ref{lem:derivedzero}.

In the half-generic case, $a=b=0, c\ne0, \delta=c$. Thus
\[
Ty\equiv cx\pmod W,
\qquad
T\ne0.
\]
If a lattice exists, then
\[
\rank T=1,
\qquad
\pi(\im T)=\R x\subset\aaa/W,
\]
where \(\pi:\aaa\rightarrow\aaa/W\). The projection is injective on \(\im T\) and intertwines \(C\) with its induced action on \(\aaa/W\). Since \(Cx\equiv(c-\sigma)x\pmod W\), the restriction of \(C\) to \(\im T\) is multiplication by \(c-\sigma\). Lemma~\ref{lem:derivedzero} gives \(C|_{\im T}=0\), hence \(c=\sigma\).
\end{proof}

\vspace{0.3cm}

\noindent\textbf{Step 2. The half-generic case}

\vspace{0.1cm}

\begin{proposition}\label{prop:halfnormal}
Suppose that $J$ is half-generic, $\rank T=1$ and $c=\sigma$. Then, after a real change of basis, $\g$ has the normal form
\begin{equation}\label{eq:introhalf}
 [Z,y]=\sigma x,\quad [S,Z]=-\sigma Z,\quad
 [S,y]=\sigma y+s,\quad [S,u]=Lu\quad(u\in W),
\end{equation}
where $W$ is a central subspace of $\nn$, $L=C|_W$ commutes with $J|_W$, and $\tr_{\R}L=0$.
\end{proposition}
\begin{proof}
By~\eqref{eq:complexlinear}, $T|_W$ is complex linear. Its real rank is even and at most one, so $T|_W=0$. Since \(Tx\in W\) while $Ty=\sigma x+q$ has nonzero image in \(\aaa/W\), rank $1$ forces
$Tx=0$. Write
\[
Cx=r,\qquad
Cy=\kappa x+\sigma y+s_0.
\]
The identity $[C,T]y=-\sigma Ty$ yields $\sigma r+Lq=0$. Set
\[
x_1=x+\sigma^{-1}q,\qquad
Z_1=Z+\sigma^{-1}Jq,\qquad
S_1=S-\sigma^{-1}\kappa Z_1.
\]
Using \(LJ=JL\) and~\eqref{eq:w}, we have
\[
[Z_1,y]=\sigma x_1,\qquad
[S_1,x_1]=0,\qquad
[S_1,Z_1]=-\sigma Z_1,\qquad
[S_1,y]=\sigma y+s,
\]
with
\[
s=s_0-\sigma^{-1}\kappa q,
\qquad
[S_1,u]=Lu\quad (u\in W).
\]
By unimodularity, $\tr_{\R}L=0$. Note that these basis changes serve the real Lie algebra and lattice problem and hence need not preserve the original orthonormal frame.
\end{proof}

\vspace{0.1cm}

\begin{proof}[{\bf Proof of Theorem~\ref{thm:mainhalf}}]
We first prove the necessity part. Suppose that \(\Gamma\) is a lattice of $G$, and set $\Lambda=\Gamma\cap N$. In the normal form,
\[
\zz=\R x\oplus W,
\qquad
[\nn,\nn]=\R x,
\]
both of which are rational characteristic ideals. Hence, by~\eqref{eq:inner}, there exists $t_0\ne0$ such that the induced actions preserve the corresponding lattices. On \(\nn/\zz\), let
\[
A_0=\operatorname{diag}(e^{-\sigma t_0},e^{\sigma t_0}),
\qquad
m:=\operatorname{tr}A_0=2\cosh(\sigma t_0)\in\Z,
\qquad
m\ge3.
\]
On \(\zz/[\nn,\nn]\simeq W\), the action is $B_0=e^{t_0L}$, hence there exists $P$ such that
\[
P^{-1}B_0P\in\mathrm{SL}(2n-4,\Z).
\]

It remains to show that $s\in\im(L-\sigma I)$. On the rational vector space $E=\nn/[\nn,\nn]$, inner automorphisms act trivially, hence the induced action is $F=e^{t_0D}$. Identify \(W\) with \(\zz/[\nn,\nn]\), a rational invariant subspace of \(E\). The vector \(Z\) is an eigenvector of eigenvalue $\lambda_-=e^{-\sigma t_0}$ with nonzero projection to \(E/W\). By Lemma~\ref{lem:shear}, there is an eigenvector of eigenvalue $\lambda_+=e^{\sigma t_0}$ projecting onto the other eigendirection. After rescaling, it is of the form
\[
y+u+\alpha Z,
\qquad
u\in W.
\]
Since \(\lambda_-\ne\lambda_+\), comparing the \(Z\)-component yields $\alpha=0$.

The matrix exponential acts on \(y\) by
\[
F(y)=\lambda_+ y+R_{t_0}s,
\qquad
R_t=\int_0^t e^{(t-v)L}e^{\sigma v}\,dv.
\]
Hence
\[
(B_0-\lambda_+ I)u+R_{t_0}s=0.
\]
For any real linear functional \(\ell\) with $\ell L=\sigma\ell$, we have
\[
\ell(B_0-\lambda_+ I)=0,
\qquad
\ell R_{t_0}=t_0\lambda_+\,\ell.
\]
Thus $\ell(s)=0$ for all such \(\ell\). By the dual characterization of the image of a linear map,
\[
s\in\im(L-\sigma I).
\]

For sufficiency, choose \(u\in W\) with $s+(L-\sigma I)u=0$. Then $[S,y+u]=\sigma(y+u)$. Put
\[
m=2\cosh(\sigma t_0)\ge3,
\qquad
K_m=\begin{pmatrix}0&-1\\1&m\end{pmatrix}\in\mathrm{SL}(2,\Z).
\]
Since \(K_m\) and \(A_0\) have the same two distinct real eigenvalues, they are conjugate over \(\R\). Choose a basis \(u_1,u_2\) of the invariant plane \(\Span\{Z,y+u\}\) in which \(e^{t_0D}\) has matrix \(K_m\), and put $z_0=[u_1,u_2]\ne0$. Then $e^{t_0D}z_0=z_0$. Define
\[
\Lambda_H=\exp\bigl(\Z u_1+\Z u_2+\tfrac12\Z z_0\bigr).
\]
The Baker--Campbell--Hausdorff formula for $2$-step nilpotent groups,
\[
\exp U\exp V=\exp\!\left(U+V+\tfrac12[U,V]\right),
\]
gives closure under products, and inversion negates the logarithm. The exponential diffeomorphism gives discreteness. Reducing first the two coordinates modulo the projected lattice and then the central coordinate modulo $\tfrac12\Z z_0$ gives compact representatives. Thus $\Lambda_H$ is cocompact and preserved by both \(e^{t_0D}\) and its inverse. Taking $\Lambda_W=P\Z^{2n-4}$ when $n>2$ and $\Lambda_W=\{0\}$ when $n=2$ yields an invariant lattice $\Lambda_H\times\Lambda_W\subset N$. Lemma~\ref{lem:semidirect} now gives a cocompact lattice in $G$.
\end{proof}

Note that in~\eqref{eq:introhalf1}, $s=[S,y]-\sigma y\in W$. For $u\in W$ and $y'=y+u$,
\[
 [S,y']-\sigma y'=s+(L-\sigma I_W)u.
\]
Thus $s\in\im(L-\sigma I_W)$ is equivalent to the existence of $y'=y+u$ satisfying $[S,y']=\sigma y'$. Let $\pi:G\to G/N\simeq\R$ be the quotient map. If $\Gamma$ is a lattice in $G$, choose $t_0\ne0$ so that $\pi(\Gamma)=t_0\Z$. Conjugation by a lift of $t_0$ in $\Gamma$ induces the monodromy. Its action on $\nn/\mathfrak z(\nn)$ has trace $2\cosh(\sigma t_0)$ and its action on $\mathfrak z(\nn)/[\nn,\nn]\simeq W$ is $e^{t_0L}$. Both conditions in Theorem~\ref{thm:mainhalf} involving $t_0$ refer to this one generator.

\begin{corollary}\label{cor:half6}
Suppose that $\g$ is unimodular and $J$ is half-generic. In real dimension four, $G$ always admits a lattice. In real dimension six, suppose in addition that $\rank T=1$ and $c=\sigma$. Then $L=\beta J|_W$ for some $\beta\in\R$ in~\eqref{eq:introhalf}, and $G$ admits a lattice if and only if some $t_0\ne0$ satisfies both
\[
2\cosh(\sigma t_0)\in\Z,\qquad
2\cos(\beta t_0)\in\{-2,-1,0,1,2\}.
\]
\end{corollary}
\begin{proof}
In real dimension four, $W=0$. The half-generic identities give $a=b=0$ and $\delta=c\ne0$, hence $\rank T=1$. Unimodularity gives $0=\tr(\ad_S)=-\sigma+(c-\sigma)+c$, so $c=\sigma$. For any integer $m\ge3$, choose $t_0=|\sigma|^{-1}\log((m+\sqrt{m^2-4})/2)$ gives $2\cosh(\sigma t_0)=m$. This is the only remaining condition in Theorem~\ref{thm:mainhalf}. In real dimension six, $W$ is a complex line. By Proposition~\ref{prop:halfnormal}, $L$ is complex linear with zero real trace. Thus $L=\beta J|_W$ and $L-\sigma I_W$ is invertible. The rotation $e^{t_0L}$ is conjugate over $\R$ to an element of $\mathrm{SL}(2,\Z)$ if and only if its trace $k=2\cos(\beta t_0)$ is integral. In fact, for $k=\pm2$ the rotation is $\pm I$, while for $k=-1,0,1$ it is conjugate to the companion matrix of $X^2-kX+1$. The assertion now follows from Theorem~\ref{thm:mainhalf} with $t_0$ in both conditions.
\end{proof}

For a family with this hyperbolic action and additional rotation blocks, see Fino and Paradiso~\cite[Theorem~4.17 and Example~4.18]{FP22}. We compare the periods in Example~\ref{ex:h6} below.

\vspace{0.3cm}

\noindent\textbf{Step 3. The degenerate case}

\vspace{0.1cm}

\begin{proposition}\label{prop:degone}
If $J$ is degenerate and $\rank T=1$, then $G$ admits no lattice.
\end{proposition}
\begin{proof}
Suppose that a lattice exists. Then $a=b=c=0$, $T|_W=0$. Write
\[
Tx=p,\qquad
Ty=q,\qquad
Cx=-\sigma x+r,\qquad
Cy=\kappa x+\delta y+s_0.
\]
By Lemma~\ref{lem:derivedzero}, $C|_{\im T}=0$. Applying \([C,T]=-\sigma T\) to \(x\) yields
\[
\sigma p=-\sigma p
\;\Longrightarrow\;
p=0.
\]
Hence \(q\ne0\). Applying \([C,T]=-\sigma T\) to \(y\) yields $\delta=\sigma$. Moreover, $Lq=0$, and by complex linearity, we have $L(Jq)=0$. Now
\[
\zz=\R x\oplus W,\qquad
[\nn,\nn]=\R q.
\]
On \(\nn/\zz\), the outer lattice generator has eigenvalues
\[
\lambda=e^{-\sigma t_0},  \lambda^{-1},
\]
with
\[
\lambda+\lambda^{-1}=m\in\Z, \quad m>2.
\]
Thus they are the two roots of the irreducible polynomial $z^2-mz+1$, in particular, we know that  $\lambda\ne1$, $\lambda^{-1}\ne1$. On the rational quotient \(\zz/[\nn,\nn]\), however, the characteristic polynomial is
\begin{equation}\label{eq:oddpoly}
\chi(z)=(z-\lambda)\frac{\det(zI-e^{t_0L})}{z-1}.
\end{equation}
The denominator accounts for the identity action on \(\R q\). Since \(e^{t_0L}\) is the real representation of a complex-linear map, Lemma~\ref{lem:parity} implies
\[
m_{e^{t_0L}}(\lambda)\equiv 0\pmod 2,
\qquad
m_{e^{t_0L}}(\lambda^{-1})\equiv 0\pmod 2.
\]
Hence their multiplicities in~\eqref{eq:oddpoly} are respectively
\[
m_{\chi}(\lambda)=m_{e^{t_0L}}(\lambda)+1\equiv 1\pmod 2,
\qquad
m_{\chi}(\lambda^{-1})=m_{e^{t_0L}}(\lambda^{-1})\equiv 0\pmod 2,
\]
which contradicts the equality of multiplicities of algebraically conjugate roots in a rational polynomial.
\end{proof}

\begin{proof}[{\bf Proof of Theorem~\ref{thm:mainrank}}]
Proposition~\ref{prop:rank} gives the rank bound, and Corollary~\ref{cor:niltypes} identifies the nilradical for each rank. Proposition~\ref{prop:generic} excludes the generic case and gives $c=\sigma$ in the half-generic case. Proposition~\ref{prop:degone} excludes rank one in the degenerate case.
\end{proof}

Suppose now that $J$ is degenerate and $T=0$. Then $\nn=\R Z\oplus\aaa$ is abelian by Proposition~\ref{prop:nilradical}. Since $p=q=0$, equations~\eqref{eq:brackets}, \eqref{eq:w} and~\eqref{eq:Dgeneral} give, relative to $\nn=\Span\{x,Z\}\oplus W\oplus\R y$,
\begin{equation}\label{eq:degD}
D=\begin{pmatrix}
-\sigma I_2&0&\binom{\kappa}{0}\\
(r,\ Jr)&L&s_0\\
0&0&\delta
\end{pmatrix},\qquad
LJ=JL,\qquad \delta-2\sigma+\tr_{\R}L=0,
\end{equation}

By Corollary~\ref{cor:aa}, $G$ admits a lattice precisely when $F=e^{t_0D}$ is conjugate over $\R$ to an element of $\mathrm{SL}(2n-1,\Z)$ for some $t_0\ne0$.

\medskip
\noindent\textbf{Step 4. The sharp dimension bound}

\smallskip
To obtain a common factorization for the dimension estimates, suppose that $J$ is degenerate and $G$ admits a lattice. By Theorem~\ref{thm:mainrank}, $T=0$. Choose $t_0$ as above and put
\[
 \lambda=e^{-\sigma t_0},\qquad \mu=e^{\delta t_0},\qquad B=e^{t_0L}.
\]
The $D$-invariant flag $W\subset W\oplus\Span\{x,Z\}\subset\nn$ in~\eqref{eq:degD} gives
\begin{equation}\label{eq:degpoly}
 \chi_F(z)=(z-\lambda)^2(z-\mu)\det(zI_W-B)\in\Z[z].
\end{equation}
Formula~\eqref{eq:degpoly} uses only the induced maps on the successive quotients and requires no diagonalizability. Since $B$ commutes with $J|_W$, every real root of its characteristic polynomial has even multiplicity by Lemma~\ref{lem:parity}. Thus $\mu$ is the unique real root of odd multiplicity in $\chi_F$, even if $\mu=\lambda$ or $\mu$ is an eigenvalue of $B$. For the corresponding statement about $D$, see Arroyo-Barberis-Diaz-Godoy-Hern\'andez~\cite[Proposition~4.15]{ABDGHeig}.

Both $F$ and $F^{-1}$ are integral in a lattice basis, so $\lambda$ and $\mu$ are algebraic units. Since $\lambda>0$ and $\lambda\ne1$, its monic minimal polynomial $p$ over $\Q$ has degree at least two. As in the argument of Andrada, del Barco and Moroianu~\cite[proof of Lemma~8.5(2)]{ABMLCP}, $p^2$ divides $\chi_F$. Indeed, $\lambda$ is a simple root of $p$ and a multiple root of $\chi_F$, so $p$ also divides $\chi_F/p$. Consequently
\begin{equation}\label{eq:degfactor}
 \chi_F=p^2 Q,\qquad Q\in\Z[z],\qquad
 \deg Q=2n-1-2\deg p,\qquad Q(\mu)=0,
\end{equation}
where $Q$ is monic by construction and integral by Gauss's lemma. Removing $p^2$ preserves the parity of all root multiplicities, which gives the last equality.

\begin{corollary}\cite{HKhom,KasuyaOT}\label{cor:dim4}
Under~\eqref{eq:standing}, in real dimension four $G$ admits a lattice if and only if $J$ is half-generic. In this case $c=\sigma$.
\end{corollary}
\begin{proof}
Theorem~\ref{thm:mainrank} excludes the generic case. In the degenerate case~\eqref{eq:degfactor} would give $3=\deg\chi_F\ge4$. This is the obstruction for the group with $D$ conjugate to $\operatorname{diag}(2\sigma,-\sigma,-\sigma)$, since $W=0$ and $\delta=2\sigma$ in~\eqref{eq:degD}. See Hasegawa and Kamishima~\cite[p.~17, case~(7)(i), Note~2 and Lemma~1]{HKhom} and Kasuya~\cite[Section~6, Remark~8]{KasuyaOT}. The half-generic assertion follows from Corollary~\ref{cor:half6} and Theorem~\ref{thm:mainrank}.
\end{proof}

\begin{proposition}\cite{ABJordan,ABMLCP,ABDGHeig}\label{prop:deg6}
In real dimension six, if $J$ is degenerate and $G$ admits a cocompact lattice, then $\delta=0$. In particular, the universal cover of every such quotient is biholomorphic to $\mathbb C^3$.
\end{proposition}
\begin{proof}
By~\eqref{eq:degfactor} we have $5=2\deg p+\deg Q$. Since $\deg p\ge2$ and $Q(\mu)=0$, necessarily $\deg p=2$ and $Q(z)=z-\mu$. Thus $\mu$ is the only root of odd multiplicity over $\mathbb C$. By Andrada and Barberis~\cite[Lemma~6.1(i)]{ABJordan}, $\mu=\pm1$. As $\mu=e^{\delta t_0}>0$ and $t_0\ne0$, this gives $\delta=0$. The assertion about the cover follows from Theorem~\ref{thm:complexcover}, proved independently in Section~\ref{sec:topology}.
\end{proof}

\begin{proof}[{\bfseries Proof of Theorem~\ref{thm:sharp8}}]
Since $J\aaa\ne\aaa$, the ideal $\aaa$ is nonzero, so $\dim_{\R}G\ge4$. Corollary~\ref{cor:dim4} excludes the degenerate case in real dimension four. In real dimension six, Proposition~\ref{prop:deg6} shows that the existence of a cocompact lattice forces $\delta=0$. Thus, if $\delta\ne0$, then
\[
 \dim_{\R}G\ge8.
\]
We now show that this bound is sharp.

Take $p(z)=z^2-3z+1$ and $Q(z)=z^3-z-1$. The roots of $p$ are $\alpha=(3+\sqrt5)/2$ and $\alpha^{-1}$. Since $Q(1)<0<Q(2)$ and its discriminant is $-23$, its roots are a real number $\rho>1$ and a non-real pair $\beta,\bar\beta$. Write $\beta=|\beta|e^{i\theta}$ and put
\[
 \sigma=\log\alpha,\qquad \delta=\log\rho,\qquad a_0=\log|\beta|.
\]
We combine the torus action of Fino-Grantcharov-Verbitsky~\cite[equation~(6.1) and Remark~6.2]{FGVsusp} with the cubic action of Andrada and Origlia~\cite[construction preceding Theorem~3.9]{AO18}. Let $\nn$ be abelian with ordered basis $x,Z,u,v,p_1,q_1,y$ and define $\g=\R S\ltimes_D\nn$ by
\begin{equation}\label{eq:sharpD}
 D=\operatorname{diag}(-\sigma I_2,\sigma I_2,a_0I_2+\theta J_0,\delta),
 \qquad J_0=\begin{pmatrix}0&-1\\1&0\end{pmatrix}.
\end{equation}
Since $\rho|\beta|^2=1$, we have $\tr D=0$. Set
\begin{equation}\label{eq:sharpJ}
\begin{gathered}
 Jx=Z,\qquad Ju=v,\qquad Jp_1=q_1,\qquad Jy=S,\\
 \aaa=\Span\{x,u,v,p_1,q_1,y\}.
\end{gathered}
\end{equation}
The subspace $V=\Span\{x,Z,u,v,p_1,q_1\}$ is abelian and $J$-invariant. For $h\in V$ we have $N_J(y,h)=DJh-JDh=0$ by~\eqref{eq:sharpD}. The tensor vanishes on $V\times V$ by abelianness and on the remaining pairs by $N_J(Jy,h)=-JN_J(y,h)$ and $N_J(y,Jy)=0$. The $D$-invariant subspace $\aaa\subset\nn$ is an abelian ideal of codimension two. We have $Jx\notin\aaa$, and $[S,Z]=-\sigma Z$ gives a non-abelian quotient. Since $\ad_Z|_{\aaa}=0$ and $[S,y]=\delta y$, the structure is degenerate with $\delta\ne0$.

As $D$ is invertible, $\nn=[\g,\g]$ is the nilradical by Proposition~\ref{prop:nilradical}. The map $e^D$ is semisimple with characteristic polynomial $p^2Q$. The direct sum of two companion matrices of $p$ and one of $Q$ is also semisimple, belongs to $\mathrm{SL}(7,\Z)$ and has the characteristic polynomial. The two real matrices are therefore conjugate over $\R$. Corollary~\ref{cor:aa} gives a cocompact lattice in the simply-connected group with Lie algebra $\g$. Example~\ref{ex:deg8nonzero} gives an explicit lattice basis.

For $n>4$, take the product of the eight-dimensional compact quotient with the complex torus $\mathbb C^{n-4}/\Z[i]^{n-4}$ and enlarge $\aaa$ by the Lie algebra of the torus. These additional central $J$-invariant directions leave $\g/\aaa$ unchanged and preserve both degeneracy and the value of $\delta$. This gives the required examples in every even real dimension at least eight. The assertion concerning the universal cover follows from Theorem~\ref{thm:complexcover}, whose proof in Section~\ref{sec:topology} is independent of the dimension bound.
\end{proof}

\vspace{0.5cm}

\section{The case of a $J$-invariant abelian ideal}\label{sec:jinvariant}
We retain the unimodularity and codimension assumptions of Section~\ref{sec:structure} and now suppose that
\begin{equation}\label{eq:invariantstanding}
 J\aaa=\aaa \quad\text{and}\quad\g/\aaa\text{ is non-abelian}.
\end{equation}
Invariance of $\aaa$ under $J$ need not make the adjoint actions on $\aaa$ complex linear.

Let $J_{\aaa}=J|_{\aaa}$. Since $J$ induces a complex structure on the two dimensional quotient, we choose $Z\in\g$ such that $\pi(Z)$ spans $[\g/\aaa,\g/\aaa]$, where $\pi\colon\g\rightarrow\g/\aaa$ denotes the quotient map. Let $S=JZ$, then
\begin{equation}\label{eq:invdata}
 \g=\R S\oplus\R Z\oplus\aaa,\qquad
 [S,Z]=-\sigma Z+v,\qquad
 A=\ad_Z|_{\aaa},\quad C=\ad_S|_{\aaa},
\end{equation}
where $\sigma\ne0$ and $v\in\aaa$. We have the following proposition:

\begin{proposition}[Lattices in $N$, see \cite{Ghorbel11}]\label{prop:invstructure}
For~\eqref{eq:invdata}, the Jacobi and integrability identities are, respectively,
\begin{equation}\label{eq:invidentities}
 [C,A]=-\sigma A,\qquad [C,J_{\aaa}]=A+J_{\aaa}AJ_{\aaa}.
\end{equation}
The operator $A$ is nilpotent, and
\[
 \nn=\R Z\oplus\aaa=\aaa+[\g,\g]
\]
is the nilradical. The group $N$ admits a lattice. The Lie algebra $\g$ is unimodular if and only if $\tr_{\R}C=\sigma$. If $G$ admits a lattice, then $\rank_{\R}A\le1$.
\end{proposition}
\begin{proof}
Since $\aaa$ is abelian, the Jacobi identity applied to $(S,Z,u)$, with $u\in\aaa$, yields $[C,A]=-\sigma A$. The identity $N_J(Z,u)=0$ reads
\[
 CJ_{\aaa}u-Au-J_{\aaa}Cu-J_{\aaa}AJ_{\aaa}u=0,
\]
which gives the second identity in~\eqref{eq:invidentities}. Since $S=JZ$ and $\aaa$ is abelian and $J$-invariant, the other Nijenhuis identities follow. Lemma~\ref{juzhenmiling} applied to $[A,C]=\sigma A$ gives nilpotency of $A$. As
\[
[\nn,\nn]=A\aaa,\qquad \ad_{\nn}^{\,j}(\nn)=A^{j}\aaa\quad(j\ge1),
\]
$\nn$ is a nilpotent ideal. Every nilpotent ideal $\mathfrak{i}\subset\g$ satisfies
\[
\pi(\mathfrak{i})\subseteq\operatorname{nil}(\g/\aaa)=\R\bar Z,
\]
where $\pi\colon\g\rightarrow\g/\aaa$, so $\mathfrak{i}\subseteq\nn$; this proves maximality. When $A=0$, $N$ is abelian and has a lattice. For $A\ne0$, we again apply the results of Ghorbel~\cite[Propositions~5 and~6]{Ghorbel11}. A nilpotent Jordan basis for $A$ gives rational structure constants for $\nn$, and hence a lattice in $N$ by Mal'cev's criterion. Since
\[
\tr A=0,\qquad \tr(\ad_u)=0,\quad u\in\aaa,
\]
the only remaining unimodularity condition is
\[
-\sigma+\tr_{\R}C=0.
\]

If $\rank A\ge2$, the argument of Lemma~\ref{lem:rationala} applies to $[Z,u]=Au$ and $[\aaa,\aaa]=0$. For a lattice $\Gamma$, the ideal $\aaa$ would be rational for the structure induced by $\Gamma\cap N$. As in Proposition~\ref{prop:rank}, the outer generator would preserve a lattice in $\nn/\aaa$ by multiplication by $e^{-\sigma t_0}$, which is impossible for $\sigma t_0\ne0$.
\end{proof}

\vspace{0.2cm}

\noindent {\bf Case 1: $\rank A=0$.}
\vspace{0.1cm}

\begin{corollary}[Lattice criterion via \cite{Bock}]\label{cor:invzero}
Assume~\eqref{eq:invariantstanding} and $A=0$. Then $\nn$ is abelian, $CJ_{\aaa}=J_{\aaa}C$ and, relative to $\nn=\R Z\oplus\aaa$,
\begin{equation}\label{eq:invDzero}
 D=\ad_S|_{\nn}=\begin{pmatrix}-\sigma&0\\v&C\end{pmatrix}.
\end{equation}
The group $G$ admits a lattice if and only if for some $t_0\ne0$ and $P\in\mathrm{GL}(2n-1,\R)$,
\begin{equation}\label{eq:invzerocriterion}
 P^{-1}
 \begin{pmatrix}
 e^{-\sigma t_0}&0\\
 \displaystyle\int_0^{t_0}e^{(t_0-s)C}e^{-\sigma s}v\,ds&e^{t_0C}
 \end{pmatrix}
 P\in\mathrm{SL}(2n-1,\Z).
\end{equation}
\end{corollary}
\begin{proof}
The first assertions follow from Proposition~\ref{prop:invstructure}. Solving the block triangular system with generator $D$ gives the displayed exponential, so Corollary~\ref{cor:aa} applies.
\end{proof}

\begin{remark}\label{rem:invnotrational}
No separate lattice condition should be imposed on $\aaa$. This ideal need not be rational with respect to a lattice in $\nn$. If it were both rational and invariant under the outer lattice generator, then the action $e^{-\sigma t_0}$ on $\nn/\aaa$ would produce the contradiction as before. The condition in~\eqref{eq:invzerocriterion} is imposed on the whole $(2n-1)$ dimensional space. Replacing $Z$ by $Z+h$ and $S$ by $S+J_{\aaa}h$ with $h\in\aaa$, the vector $v$ becomes $v+(C+\sigma I_{\aaa})h$. Hence $v$ can be eliminated by such a change if and only if $v\in\im(C+\sigma I_{\aaa})$; however, the theorem requires no assumption of this kind. Here $I_{\aaa}$ is the identity operator, while $J_{\aaa}=J|_{\aaa}$.
\end{remark}

\vspace{0.2cm}

\noindent {\bf Case 2: $\rank A=1$.}

\vspace{0.1cm}

Write
\begin{equation}\label{eq:invrankone}
 Au=\alpha(u)x\quad u\in\aaa,\qquad
 x\ne0,\quad\alpha\ne0,\qquad k=\alpha(J_{\aaa}x).
\end{equation}
By nilpotency, $\alpha(x)=0$. The number $k$ is unchanged under rescaling $x$ and inversely rescaling $\alpha$.

\begin{lemma}\label{lem:invoneobstruction}
If $\rank A=1$ and $G$ admits a lattice, then $Cx=0$ and $k=\sigma$.
\end{lemma}
\begin{proof}
The subspace $[\mathfrak{n},\mathfrak{n}]=\mathbb{R}x$ is central and rational with respect to the structure induced by $\Gamma\cap N$. An outer lattice generator acts on it as a positive automorphism of a one dimensional lattice. Hence $Cx=0$, as in Lemma~\ref{lem:derivedzero}. Now applying the first identity in~\eqref{eq:invidentities} to $u\in\mathfrak{a}$ yields
\[
 \alpha C=\sigma\alpha.
\]
Applying the second identity to $x$ yields $CJ_{\aaa}x=kJ_{\aaa}x$. Evaluating $\alpha CJ_{\aaa}x$ in these two ways gives $k^2=\sigma k$. Consequently, either $k=0$ or $k=\sigma$.

Assume that $k=0$. Consider the $J_{\aaa}$-invariant subspace
\[
 H=\ker\alpha\cap\ker(\alpha J_{\aaa}).
\]
Since $J_{\aaa}^2=-I_{\mathfrak{a}}$, the real functionals $\alpha$ and $\alpha J_{\aaa}$ are linearly independent. From
\[
 \alpha[C,J_{\aaa}]=k\alpha J_{\aaa}
\]
together with $\alpha C=\sigma\alpha$, we deduce that $\alpha J_{\aaa}C=\sigma\alpha J_{\aaa}$. Consequently, $H$ is preserved by $C$. On $H$, the identity $[C,J_{\aaa}]=x\alpha+(J_{\aaa}x)(\alpha J_{\aaa})$ vanishes, so the restriction $L=C|_H$ is complex linear. Furthermore, $x,J_{\aaa}x\in H$ and $Lx=L(J_{\aaa}x)=0$.

The center of $\mathfrak{n}$ equals $\mathfrak{z}=\ker\alpha$, while $[\mathfrak{n},\mathfrak{n}]=\mathbb{R}x$. On the quotient $\mathfrak{n}/\mathfrak{z}$, the outer generator has eigenvalues
\[
 \lambda_-=e^{-\sigma t_0},\qquad \lambda_+=e^{\sigma t_0}.
\]
To see this, $D$ acts by $-\sigma$ on $\mathfrak{n}/\mathfrak{a}$ and by $\sigma$ on $\mathfrak{a}/\mathfrak{z}$. The induced lattice yields $\lambda_-+\lambda_+=m\in\mathbb{Z}$ with $m>2$, so that $\lambda_-$ and $\lambda_+$ are algebraically conjugate roots of the irreducible polynomial $z^2-mz+1$.

On $\mathfrak{z}/H$, the operator $C$ acts as multiplication by $\sigma$, which follows from $\alpha J_{\aaa}C=\sigma\alpha J_{\aaa}$. Hence the characteristic polynomial of the generator on the rational quotient $\mathfrak{z}/[\mathfrak{n},\mathfrak{n}]$ is given by
\begin{equation}\label{eq:invodd}
 \chi(z)=(z-\lambda_+)\frac{\det(zI_H-e^{t_0L})}{z-1},
\end{equation}
where $I_H$ denotes the identity on $H$. Although the real filtration used in calculating this polynomial need not be rational, the polynomial itself is rational, since $\mathfrak{z}$ and $[\mathfrak{n},\mathfrak{n}]$ are characteristic rational ideals. Inner automorphisms act trivially on these quotients. By Lemma~\ref{lem:parity}, the multiplicities of $\lambda_-$ and $\lambda_+$ in the determinant in~\eqref{eq:invodd} are even. As $\lambda_-,\lambda_+\ne1$, their multiplicities in $\chi$ are respectively even and odd. This contradicts their algebraic conjugacy. Consequently, $k=\sigma$.
\end{proof}

\begin{theorem}\label{thm:invone}
Assume~\eqref{eq:invariantstanding} and $\rank A=1$, with notation~\eqref{eq:invrankone}. $G$ admits a lattice if and only if all the following conditions hold:
\begin{enumerate}[label=\textup{(\roman*)}]
\item $Cx=0$ and $\alpha(J_{\aaa}x)=\sigma$.
\item Under \textup{(i)}, put $y=J_{\aaa}x$ and $H=\ker\alpha\cap\ker(\alpha J_{\aaa})$. Then $H$ is $C$- and $J_{\aaa}$-invariant. Write
\[
\aaa=\Span\{x,y\}\oplus H,\qquad v=a_0x+a_1y+w,\quad w\in H,
\]
With $L=C|_H$, the required condition is $w\in\im(L+\sigma I_H)$.
\item There exist $t_0\ne0$ and, if $H\ne0$, a matrix $Q\in\mathrm{GL}(2n-4,\R)$ such that
\[
2\cosh(\sigma t_0)\in\Z,\qquad
Q^{-1}e^{t_0L}Q\in\mathrm{SL}(2n-4,\Z).
\]
In particular, when $H=0$, the second condition in \textup{(iii)} is not required.
\end{enumerate}
\end{theorem}
\begin{proof}
Lemma~\ref{lem:invoneobstruction} gives \textup{(i)} whenever a lattice exists. Assume \textup{(i)}, substituting $A=x\alpha$ and $Cx=0$ into $[C,A]=-\sigma A$ gives $\alpha C=\sigma\alpha$. Applying the second identity of~\eqref{eq:invidentities} to $x$ gives $Cy=\sigma y$. Applying $\alpha$ to the same identity gives $\sigma\alpha J_{\aaa}-\alpha J_{\aaa}C=\sigma\alpha J_{\aaa}$, hence $\alpha J_{\aaa}C=0$. Thus $C$ preserves $H$, and $J_{\aaa}$ preserves it since $J_{\aaa}^2=-I$. The restrictions of $\alpha$ and $\alpha J_{\aaa}$ to $(x,y)$ have rows $(0,\sigma)$ and $(\sigma,0)$. Their determinant is $-\sigma^2\ne0$, proving the direct sum in \textup{(ii)}. Both $A$ and $AJ_{\aaa}$ vanish on $H$, so~\eqref{eq:invidentities} makes $L$ complex linear. Also $H\subset\zz(\nn)$. Replacing $Z$ by
\[
 Z'=Z-\frac{a_0}{\sigma}x-\frac{a_1}{2\sigma}y
\]
while keeping $S$ fixed produces the real normal form
\begin{equation}\label{eq:invonenormal}
 [Z',y]=\sigma x,\quad [S,Z']=-\sigma Z'+w,\quad
 [S,y]=\sigma y,\quad [S,x]=0,\quad [S,h]=Lh\ (h\in H).
\end{equation}
In particular, $\mathfrak{n}\simeq\mathfrak{h}_3\oplus\mathbb{R}^{2n-4}$.

Let $\widehat{Z}=y$, $\widehat{y}=Z'$, $\widehat{x}=x$, and $\widehat{\sigma}=-\sigma$. Then~\eqref{eq:invonenormal} coincides with~\eqref{eq:introhalf}, with $W$ replaced by $H$, $s$ by $w=[S,Z']+\sigma Z'$ and $L=C|_H$. In the presence of a lattice, unimodularity gives $\operatorname{tr}_{\mathbb{R}}L=0$. Because the proof of Theorem~\ref{thm:mainhalf} requires only these real brackets and the complex linearity of $L$, it gives (ii) and (iii), with $L-\widehat{\sigma}I_H=L+\sigma I_H$.

Conversely, (i) yields~\eqref{eq:invonenormal}. Because $\det e^{t_0L}=1$, the condition (iii) gives $\operatorname{tr}_{\mathbb{R}}L=0$. By (ii), take $h\in H$ such that $w+(L+\sigma I_H)h=0$, and put $Z''=Z'+h$. Then $[S,Z'']=-\sigma Z''$. The hyperbolic action on $\operatorname{Span}\{Z'+h,y\}$ then has determinant one and integral trace, and therefore preserves a rank two lattice. Adding half the integral span of the bracket of its generators produces an invariant Heisenberg lattice, as in the proof of Theorem~\ref{thm:mainhalf}. For $H\ne0$, condition \textup{(iii)} supplies the invariant lattice $Q\Z^{2n-4}$ in $H$. For $H=0$ take the trivial lattice. Their product forms an invariant lattice in $N$, and Lemma~\ref{lem:semidirect} then gives rise to a cocompact lattice in $G$.
\end{proof}

\begin{remark}\label{cor:invcomplete}
Under~\eqref{eq:invariantstanding}, Proposition~\ref{prop:invstructure}, Corollary~\ref{cor:invzero} and Theorem~\ref{thm:invone} give a complete lattice criterion. In particular, whenever a lattice exists,
\[
 \nn\simeq\R^{2n-1}\quad\text{or}\quad
 \nn\simeq\mathfrak h_3\oplus\R^{2n-4}.
\]
\end{remark}

\begin{proposition}\label{prop:changeideal}
Let $\g$ be unimodular with complex structure $J$ and let $\aaa$ be an abelian ideal of real codimension two with non-abelian quotient. We consider both possibilities for $J\aaa$.
\begin{enumerate}[label=\textup{(\roman*)}]
\item If $J\aaa\ne\aaa$ and $J$ is half-generic with $\rank T=1$ and $c=\sigma$, the ideal $\mathfrak b_0=\nn\cap J\nn$ is abelian, $J$-invariant and of codimension two. Its quotient is non-abelian. For this ideal the data in Theorem~\ref{thm:invone} satisfy \textup{(i)}, and conditions \textup{(ii)} and \textup{(iii)} are precisely those of Theorem~\ref{thm:mainhalf}.
\item Conversely, under~\eqref{eq:invariantstanding}, if $\rank A=1$ and \textup{(i)} of Theorem~\ref{thm:invone} holds, there is a non-$J$-invariant abelian ideal of codimension two with non-abelian quotient for which $J$ is half-generic, $\rank T=1$ and $c$ equals the new quotient parameter.
\end{enumerate}
\end{proposition}
\begin{proof}
For \textup{(i)}, retain the original $y,S=Jy$ and use $x_1,Z_1=Jx_1$ from Proposition~\ref{prop:halfnormal}. Then
\[
 \begin{gathered}\mathfrak b_0=W\oplus\Span\{x_1,Z_1\},\\
 [S,x_1]=0,\quad [S,Z_1]=-\sigma Z_1,\quad
 [S,y]=\sigma y+\kappa x_1+s.\end{gathered}
\]
Since $[Z_1,y]=\sigma x_1$ and $Z_1$ commutes with $x_1$ and $W$, these equations show that $\mathfrak b_0$ is an abelian ideal. Its equality with $\nn\cap J\nn$ follows from $\nn=\mathfrak b_0\oplus\R y$ and $Jy\notin\nn$. The new quotient directions are $y,S$, with parameter $\sigma'=-\sigma$. On $\mathfrak b_0$, $\ad_y$ sends $Z_1$ to $-\sigma x_1$ and kills $x_1,W$. Thus $k'=\sigma'$, $H'=W$, $w'=s$ and $L'=L$. In particular $L'+\sigma'I=L-\sigma I$, and changing the sign of $\sigma$ leaves the trace condition unchanged.

For \textup{(ii)}, use~\eqref{eq:invonenormal} and set
\[
 \mathfrak b_1=H\oplus\Span\{x,Z'\}.
\]
The displayed brackets show that $\mathfrak b_1$ is an abelian ideal and $[S,y]=\sigma y$ gives a non-abelian quotient. Since $Jx=y$ and $JZ'\equiv S\pmod{\aaa}$, the images of $Jx,JZ'$ form a basis modulo $\mathfrak b_1$. Hence $\mathfrak b_1\cap J\mathfrak b_1=H$. Take $x,Z'$ as the two adapted vectors in $\mathfrak b_1$. Then $[Jx,Z']=-\sigma x$ and $[Jx,x]=[Jx,H]=0$. Since $JZ'=S-(a_0/\sigma)y+(a_1/(2\sigma))x$, we also have
\[
 [Jx,JZ']=-\sigma Jx,\qquad [JZ',Z']=-\sigma Z'+a_0x+w,\qquad
 [JZ',h]=Lh\quad(h\in H).
\]
Thus the new data have $b=0$, $c=-\sigma=\sigma'$ and rank one. The term $a_0x$ disappears upon replacing $Z'$ by $Z'-(a_0/\sigma)x$ in the real normal form, keeping $JZ'$ fixed. The remaining term is $s=w$, and $L-\sigma'I_H=L+\sigma I_H$.
\end{proof}

\vspace{0.5cm}

\section{Universal covers and cohomology groups}\label{sec:topology}
Throughout this section we use the hypotheses of Theorem~\ref{thm:complexcover}. Write $N$ for the connected nilradical and $\Lambda=\Gamma\cap N$. We first prove the universal cover theorem and then treat the topology of both types of nilradical.

Hasegawa-Rollenske-Sillari-Tomassini-Wehler~\cite[Theorem~1.2]{Hasegawa26} proved that a simply-connected nilpotent Lie group with a left-invariant complex structure is biholomorphic to a complex Euclidean space. For the solvable groups considered here we need to determine how the fibers of a quotient map fit together holomorphically. We first give an argument that also applies in Appendix~A.

\begin{lemma}\label{lem:affinebundle}
Let $G$ be a connected Lie group with a left-invariant complex structure $J$. Suppose that $V$ is a $J$-invariant abelian ideal of real dimension $2m$ and that $A=\exp V$ is closed and simply-connected. Then the projection $\pi:G\to B=G/A$ is a holomorphic fiber bundle with structure group $\mathrm{Aff}(\mathbb C^m)$. If $B$ is Stein and contractible, there is a biholomorphism $G\simeq B\times\mathbb C^m$ over $B$.
\end{lemma}
\begin{proof}
The induced complex structure on $\g/V$ is integrable since its Nijenhuis tensor is the projection of that of $J$. Thus $\pi$ is a holomorphic submersion. Fix $b_0\in B$ and a local holomorphic section $s:U\to G$ near $b_0$. For every $g\in G$, normality gives $\pi^{-1}(\pi(g))=gA=Ag$. Thus left translation by $A$ preserves each fiber and acts freely and transitively on it. For $b\in U$ the diffeomorphism
\[
 P_b:V\longrightarrow\pi^{-1}(b),\qquad v\longmapsto\exp(v)s(b)
\]
pulls $J$ back to a translation-invariant complex structure $J_b$ on $V$. Indeed, $A$ is abelian and its left translations are holomorphic. The map $(b,v)\mapsto P_b(v)$ is smooth, and $J_b=(d_0P_b)^{-1}J_{s(b)}d_0P_b$ depends smoothly on $b$, where the inverse is taken on the vertical tangent space.

For $v\in V$ let $X_v$ be the real vector field generated by $g\mapsto\exp(tv)g$. Its $(1,0)$ part $Z_v=(X_v-iJX_v)/2$ is holomorphic. In the coordinates $P_b$ the complex flow of $Z_v$ is translation by
$(\operatorname{Re}z)v+(\operatorname{Im}z)J_bv$ at time $z\in\mathbb C$. Hence these flows commute and exist for all complex times. In a holomorphic chart the local flow depends jointly holomorphically on time and initial point by \cite[Theorem~1.1]{IY}. For any prescribed complex time, cover the trajectory along the straight time segment by finitely many such charts and subdivide the segment accordingly. Composing the local flows gives holomorphic dependence near the prescribed initial point and time, by uniqueness and the flow law.

Choose $v_1,\ldots,v_m\in V$ forming a complex basis for $(V,J_{b_0})$. After shrinking $U$ they form a complex basis for $(V,J_b)$ for every $b\in U$. Write $\Phi_j$ for the flow of $Z_{v_j}$. The holomorphic map
\[
 (b,z)\longmapsto
 \Phi_1(z_1,\cdot)\circ\cdots\circ\Phi_m(z_m,\cdot)(s(b))
\]
from $U\times\mathbb C^m$ to $\pi^{-1}(U)$ restricts on each fiber, in the coordinates $P_b$, to the complex linear isomorphism given by this basis. It is bijective with invertible differential, hence biholomorphic. Changing the section translates the origin in each fiber, and changing the basis gives a complex linear map. The transition maps therefore have the form $z\mapsto M(b)z+q(b)$. Evaluation at zero and at the standard basis vectors shows that $M$ and $q$ are holomorphic.

Now suppose that $B$ is Stein and contractible. The affine transition maps constructed above define a holomorphic principal $\mathrm{Aff}(\mathbb C^m)$-bundle over $B$. Contractibility of $B$ makes this principal bundle topologically trivial. Since $\mathrm{Aff}(\mathbb C^m)$ is a complex Lie group and $B$ is Stein, the Oka--Grauert principle~\cite{GrauertCover} implies that the principal bundle is holomorphically trivial (see also Forstneri\v{c} and L\'arusson~\cite[Theorem~3.1 and Corollary~3.2]{FLcover}). The associated affine bundle is therefore biholomorphic to $B\times\mathbb C^m$ over $B$.
\end{proof}

\begin{proof}[Proof of Theorem~\ref{thm:complexcover}]
For $J\aaa=\aaa$ take $V=\aaa$ and $Y=Z$ as in~\eqref{eq:invdata}. For $J\aaa\ne\aaa$ take
\[
 V=W\oplus\Span\{x,Z\}=\nn\cap J\nn,\qquad Y=y.
\]
In fact, in the invariant case $JZ=S\notin\nn$. In the other case $Jy=S\notin\nn$ and $W\oplus\Span\{x,Jx\}$ is $J$-invariant of codimension one in $\nn$. In either case we use the original $J$-adapted vectors. If $J\aaa=\aaa$, the ideal $V=\aaa$ is abelian. For $J\aaa\ne\aaa$, Theorem~\ref{thm:mainrank} excludes the generic case. In the half-generic case Proposition~\ref{prop:generic} gives $\rank T=1$ and $c=\sigma$, so Proposition~\ref{prop:changeideal} applies. In the degenerate case Theorem~\ref{thm:mainrank} gives $T=0$. Hence $\nn$ is abelian and~\eqref{eq:degD} shows that $D$ preserves $V$, making $V$ an ideal. In all cases $\exp V$ is closed and simply-connected since $\exp:\nn\to N$ is a diffeomorphism and $N$ is closed. The quotient $B=G/\exp V$ is simply-connected since $G$ is simply-connected and $\exp V$ is connected. In $\g/V$ write $[\bar S,\bar Y]=\nu\bar Y$. Then $J\bar Y=\bar S$ and
\[
 \nu=-\sigma\quad(J\aaa=\aaa),\qquad
 \nu=\delta=\sigma\quad(\text{half-generic}),\qquad
 \nu=\delta\quad(\text{degenerate}).
\]
The middle equality follows from $\delta=c$ and Proposition~\ref{prop:generic}. Since $\nn/V=\R\bar Y$, the inclusion $[\g,\nn]\subseteq V$ is equivalent to $\nu=0$. In this case $B$ is the simply-connected abelian real plane with its invariant complex structure, hence $B\simeq\mathbb C$. For $\nu\ne0$, take global coordinates $(u,t)$ on $B$ with left-invariant fields $\bar Y=e^{\nu t}\partial_u$ and $\bar S=\partial_t$. The map $(u,t)\mapsto\nu u+i e^{\nu t}$ is a diffeomorphism onto $\mathbb H$ whose differential sends $\bar Y,\bar S$ to $\nu e^{\nu t},i\nu e^{\nu t}$, respectively. It is therefore biholomorphic. Both bases are contractible and Stein, so Lemma~\ref{lem:affinebundle} gives $\widetilde M\simeq B\times\mathbb C^{n-1}$. For $B=\mathbb H$ the projection followed by a Cayley transform is a bounded nonconstant holomorphic function. Liouville's theorem on complex lines rules out such a function on $\mathbb C^n$.

In the degenerate case with $\nu=\delta=0$ we can also write the product coordinates explicitly. Here $T=0$ and $\nn=V\oplus\R y$ is abelian. Write $D=\ad_S|_{\nn}$. By~\eqref{eq:degD}, $D$ preserves $V$, $D|_V$ is complex linear and $Dy\in V$. In global semidirect product coordinates $(v,u,t)$ corresponding to $\exp(v+uy)\exp(tS)$ put $h(t)=e^{tD}y-y\in V$. The left-invariant fields associated to $y,S$ are $\partial_u+h(t)$ and $\partial_t$, respectively. On the vertical tangent space $V$ the complex structure is constant because $e^{tD}|_V$ commutes with $J$. Identify $(V,J)$ with $\mathbb C^{n-1}$. The map
\[
 (v,u,t)\longmapsto
 \left(v+i\int_0^t h(s)\,ds,\ u+it\right)
\]
has complex-linear differential on $V$. Its differential sends the two remaining fields to $(h(t),1)$ and $(ih(t),i)$, respectively, so it is holomorphic. The second coordinate recovers $u,t$, after which the first recovers $v$ by translation. The map is therefore a biholomorphism from $\widetilde{M}$ onto $\mathbb C^n$, including when $Dy\ne0$.
\end{proof}

\vspace{0.1cm}

The topology of a compact quotient depends on the monodromy of its nilradical bundle. The following formula applies to both choices of the ideal, whether or not it is $J$-invariant.

\begin{proposition}\label{prop:mappingbetti}
Under the hypotheses of Theorem~\ref{thm:complexcover}, the quotient $M$ fibers over $S^1$ with fiber $F=\Lambda\backslash N$. If $T=0$ or $A=0$ in the respective cases, then $F$ is a torus of real dimension $2n-1$. In rank one, $N\simeq H_3\times\R^{2n-4}$, where $H_3$ is the simply-connected three-dimensional Heisenberg group. Let $f:F\to F$ be the monodromy and set
\[
 r_k=\dim\ker(f^*-I:H^k(F;\R)\to H^k(F;\R)),
\]
with $r_k=0$ outside the fiber degrees. Then
\begin{equation}\label{eq:wangbetti}
 b_k(M)=r_k+r_{k-1}.
\end{equation}
Moreover, $M$ is aspherical, $\pi_1(M)=\Gamma$, $\chi(M)=0$ and $b_k(M)=b_{2n-k}(M)$.
\end{proposition}
\begin{proof}
Theorem~\ref{thm:mainrank} and Corollary~\ref{cor:niltypes} give the two possibilities for $N$ if $J\aaa\ne\aaa$. For $J\aaa=\aaa$ they follow from Proposition~\ref{prop:invstructure} and~\eqref{eq:invonenormal}. Proposition~\ref{prop:standard} gives the lattice $\Lambda$ in $N$ and identifies the image of $\Gamma$ in $G/N\simeq\R$ with $t_0\Z$. Projection therefore induces
\[
 \Lambda\backslash N\ \longrightarrow\ M\ \longrightarrow\
 t_0\Z\backslash\R.
\]
Choose a lift $\gamma\in\Gamma$ of $t_0$. Trivializing the bundle over one interval presents $M$ as the mapping torus
\[
 (F\times[0,1])/\bigl((x,1)\sim(f(x),0)\bigr).
\]
The choice of $\gamma$ also splits the fundamental group extension
\[
 1\longrightarrow\Lambda\longrightarrow\Gamma
 \longrightarrow\Z\longrightarrow1.
\]
Replacing the generator by its inverse reverses the monodromy.

Write $U_j=f^*-I$ on $H^j(F;\R)$. The mapping-torus sequence of~\cite[Example 2.48]{Hatcher}, dualized over $\R$, gives
\[
 H^{k-1}(F;\R)\xrightarrow{U_{k-1}}H^{k-1}(F;\R)
 \longrightarrow H^k(M;\R)\longrightarrow
 H^k(F;\R)\xrightarrow{U_k}H^k(F;\R).
\]
Exactness identifies the kernel of restriction to the fiber with $\operatorname{coker}U_{k-1}$ and the image with $\ker U_k$. Thus
\[
 0\longrightarrow\operatorname{coker}U_{k-1}
 \longrightarrow H^k(M;\R)\longrightarrow\ker U_k\longrightarrow0.
\]
Since $U_j$ is an endomorphism of a finite-dimensional vector space,
\[
 \dim\operatorname{coker}U_j=b_j(F)-\rank U_j
 =\dim\ker U_j=r_j.
\]
Taking dimensions in the short exact sequence gives~\eqref{eq:wangbetti}, including $k=0$ and $k=2n$ with the stated convention.

In both cases, $N$ is simply-connected and nilpotent, so $\exp\colon\nn\to N$ is a diffeomorphism. Hence $\widetilde{M}$ is diffeomorphic to $N\times\R\simeq\R^{2n}$. It follows that $\pi_1(M)=\Gamma$ and $\pi_j(M)=0$ for $j\ge2$. The two terms in the Betti formula contribute opposite alternating sums,
\[
 \chi(M)=\sum_{k=0}^{2n}(-1)^k r_k+
          \sum_{k=0}^{2n}(-1)^k r_{k-1}=0.
\]
Finally $J$ orients $M$. The Poincar\'e pairing between degrees $k$ and $2n-k$ is nondegenerate and gives $b_k(M)=b_{2n-k}(M)$.
\end{proof}

When $N$ is abelian, take $D$ from~\eqref{eq:degD} or~\eqref{eq:invDzero} as appropriate. Let $t_0$ generate the projected lattice and let the columns of $P$ form a basis of $\Lambda$. Up to reversing the base generator, the torus monodromy is affine with linear part $K_\Gamma=P^{-1}e^{t_0D}P\in\mathrm{SL}(2n-1,\Z)$. Translation acts trivially on cohomology. Since $H^\bullet(F;\R)$ is the exterior algebra on $H^1(F;\R)$, Proposition~\ref{prop:mappingbetti} gives
\begin{align}
 r_k&=\dim\ker(\bigwedge^k K_{\Gamma}^*-I),\label{eq:torusbetti}\\
 b_1(M)&=1+\dim\ker(K_{\Gamma}^*-I).\label{eq:torusbfirst}
\end{align}
For a split lattice, \eqref{eq:torusbfirst} recovers Bock's formula~\cite[Proposition~4.7]{Bock}, since $\dim\ker(K_\Gamma^*-I)=2n-1-\rank(K_\Gamma-I)$. For weakly completely solvable groups, Kasuya~\cite[Theorem~5.3]{KasuyaOT} proved that $H^1(\g)\cong H^1(M;\R)$. The mapping-torus argument in Proposition~\ref{prop:mappingbetti} requires no weak complete solvability assumption.

In fact, $r_0=1$ since $F$ is connected. For semisimple $K_\Gamma$, wedges of eigenvectors of $K_\Gamma^*$ form an eigenbasis over $\mathbb C$. Thus $r_k$ counts the $k$-element index sets whose eigenvalues have product one. For arbitrary $K_\Gamma$, \eqref{eq:torusbetti} gives the geometric multiplicity of one directly. Reversing the generator leaves the fixed space unchanged since $B^{-1}-I=-B^{-1}(B-I)$ for any invertible $B$.

For the product lattices constructed in the proofs of Theorems~\ref{thm:mainhalf} and~\ref{thm:invone}, write $F=F_H\times T^{2n-4}$, where $F_H$ is the three-dimensional Heisenberg nilmanifold. Choose an invariant coframe on $F_H$ with $d\alpha=d\beta=0$ and $d\eta=\alpha\wedge\beta$. Nomizu's theorem~\cite{Nomizu} gives the following cohomology representatives and monodromy eigenvalues, with $\lambda_-=e^{-\sigma t_0}$ and $\lambda_+=\lambda_-^{-1}$.
\[
\begin{array}{c|c|c}
 k & \text{representatives on } F_H & \text{eigenvalues}\\ \hline
0&1&1\\
1&\alpha,\ \beta&\lambda_-,\ \lambda_+\\
2&\alpha\wedge\eta,\ \beta\wedge\eta&\lambda_-,\ \lambda_+\\
3&\alpha\wedge\beta\wedge\eta&1
\end{array}
\]
For $j=0,1,2,3$, set $Z^j_H=\ker(d:\bigwedge^j\mathfrak h_3^*\to\bigwedge^{j+1}\mathfrak h_3^*)$ and $B^j_H=d(\bigwedge^{j-1}\mathfrak h_3^*)$, with $B_H^0=0$. Write $\langle\,\cdot\,\rangle$ for real span and juxtaposition of forms for wedge product in this table. Then $H^j(F_H;\R)=Z_H^j/B_H^j$:
\[
\begin{array}{c|c|c|c}
j & Z_H^j & B_H^j & \dim H^j(F_H;\R)\\\hline
0 & \R & 0 &1\\
1 & \langle\alpha,\beta\rangle &0&2\\
2 & \langle\alpha\beta,\alpha\eta,\beta\eta\rangle &\langle\alpha\beta\rangle &2\\
3 & \langle\alpha\beta\eta\rangle &0&1
\end{array}
\]
Here $d\eta=\alpha\beta$, while $d(\alpha\eta)=-\alpha\alpha\beta=0$ and $d(\beta\eta)=-\beta\alpha\beta=0$.

Choose the coframe so that $\alpha,\beta$ are eigenvectors of the induced pullback on the dual of the abelianization, with eigenvalues $\lambda_-$ and $\lambda_+$, respectively. Choose $\eta$ to annihilate the invariant two-plane in the Heisenberg factor. Since $\lambda_-\lambda_+=1$, the action fixes the center pointwise and hence fixes this $\eta$. Wedging the degree-one representatives with $\eta$ therefore gives eigenvalues $\lambda_-,\lambda_+$ in degree two. The volume class has eigenvalue $\lambda_-\lambda_+=1$. The K\"unneth decomposition now reads
\[
 H^k(F;\R)=\bigoplus_{i+j=k}
 H^i(F_H;\R)\otimes H^j(T^{2n-4};\R).
\]

On the summand $H^i(F_H)\otimes H^j(T^{2n-4})$, tensor the degree-$i$ action in the table with $\bigwedge^j(e^{t_0L})^*$. Summing fixed-space dimensions over $i+j=k$ gives $r_k$. For an arbitrary lattice use its actual monodromy on $H^k(\Lambda\backslash N;\R)$ in~\eqref{eq:wangbetti}.

\vspace{0.2cm}

\section{Examples}\label{sec:examples}

We first exhibit the integral matrices used in the lattice criteria. We then illustrate the two obstructions in Theorems~\ref{thm:mainrank} and~\ref{thm:mainhalf} and construct a lattice attaining the bound in Theorem~\ref{thm:sharp8}.

\begin{example}\label{ex:invzero}
For the case $J\aaa=\aaa$ and $A=0$, take the Inoue surface construction of Andrada and Origlia~\cite[construction preceding Theorem~3.9 and Remark~3.10(i)]{AO18} with $(m,n)=(0,-1)$. Let $\rho>1$ and $\beta,\bar\beta$ be the roots of $f(z)=z^3-z-1$, with $\beta=|\beta|e^{i\theta}$ non-real. On the abelian ideal $\nn=\R Z\oplus\mathbb C$ let
\[
 D=\ad_S|_{\nn},\qquad D(r,z)=\bigl((\log\rho)r,(\log|\beta|+i\theta)z\bigr).
\]
Set $\aaa=\mathbb C$, $J|_{\aaa}=i$ and $JZ=S$. Then $D|_{\aaa}$ is complex linear, $\tr D=0$ since $\rho|\beta|^2=1$, and $[S,Z]=(\log\rho)Z$. This is the $S^0$ model of~\cite[p.~17, case~(8)]{HKhom} and~\cite[Section~6, Remark~7]{KasuyaOT}.

The map $e^D$ has the same three distinct eigenvalues as
\[
 K_{\rm cub}=\begin{pmatrix}0&0&1\\1&0&1\\0&1&0\end{pmatrix}\in\mathrm{SL}(3,\Z).
\]
Thus Corollary~\ref{cor:invzero} gives a lattice at time one. Since $f$ has no rational root, it is irreducible over $\Q$ (see also Kanda~\cite[Lemma~4.7]{KandaOT}). A rational invariant plane would give a quadratic factor of $f$. Hence $\aaa$ is not rational for this lattice, as in Remark~\ref{rem:invnotrational}.
\end{example}

\begin{example}\label{ex:h4}
Consider the Inoue surface model of type $S^+$ in~\cite[Sections~3 and~5, case~(6)]{HasegawaComplex} with $q=0$ (see also~\cite[Remark~2.2]{Petcu}). In the notation of~\eqref{eq:introhalf} take $Jx=Z$, $Jy=S$ and
\[
 [Z,y]=x,\qquad [S,Z]=-Z,\qquad [S,y]=y.
\]
For the real group see Kasuya~\cite[Section~4, Example~1]{KasuyaOT}, and for these brackets and $J$ see Fino and Paradiso~\cite[equations~(4.14)--(4.15)]{FP22}. The ideal $\aaa=\Span\{x,y\}$ gives the half-generic case $c=\sigma=1$ with $W=0$. Put
\[
 \lambda=\frac{3+\sqrt5}{2},\qquad t_0=\log\lambda,\qquad
 K=\begin{pmatrix}2&1\\1&1\end{pmatrix}.
\]
Whenever $Fh=\lambda^{-1}h$ and $Fk=\lambda k$ for independent vectors $h,k$, put
\begin{equation}\label{eq:pairbasis}
 U_{h,k}=h+k,\qquad V_{h,k}=(\lambda^{-1}-2)h+(\lambda-2)k.
\end{equation}
Since $\lambda+\lambda^{-1}=3$, the matrix of $F$ on this ordered basis is $K$. Apply this to $D=\ad_S|_{\nn}$, $F=e^{t_0D}$ and $(h,k)=(Z,y)$. Writing $U=U_{Z,y}$ and $V=V_{Z,y}$ gives $[U,V]=\sqrt5\,x$. The invariant Heisenberg lattice
\[
 \Lambda=\exp\bigl(\Z U+\Z V+\tfrac12\Z[U,V]\bigr)
\]
therefore gives a cocompact lattice $t_0\Z\ltimes\Lambda$ by Lemma~\ref{lem:semidirect}.

The same lattice illustrates Proposition~\ref{prop:changeideal}. For the $J$-invariant ideal $\Span\{x,Z\}$ the quotient directions are $y,S$, the new parameter is $\sigma'=-1$ and $\ad_y(Z)=-x$. Thus Theorem~\ref{thm:invone} with $H=0$ gives the same trace condition $2\cosh t_0=3$.
\end{example}

\begin{example}\label{ex:h6}
Extend Example~\ref{ex:h4} by a plane $W=\Span\{p,q\}$ central in $\nn$, with $Jp=q$ and $L=\ad_S|_W=\pi J|_W/(2t_0)$. Enlarge $\aaa$ by $W$. The two traces in Corollary~\ref{cor:half6} are $3$ and $0$ at the same time $t_0$. The quarter-turn $e^{t_0L}$ preserves $\Z p+\Z q$, so
\[
 t_0\Z\ltimes\bigl(\Lambda\times(\Z p+\Z q)\bigr)
\]
is a lattice. In Fino and Paradiso~\cite[Example~4.18]{FP22} the added rotations are full turns at their chosen period. Here passing to the subgroup of index four generated by the fiber lattice and the time $4t_0$ makes the rotation trivial. By~\eqref{eq:wangbetti}, the two additional fixed directions raise $b_1$ from one to three.
\end{example}

\begin{example}\label{ex:d6}
To realize Proposition~\ref{prop:deg6}, take $\nn$ abelian with ordered basis $x,Z,u,v,y$ and set
\[
 D=\ad_S|_{\nn}=\operatorname{diag}(-1,-1,1,1,0),
 \qquad Jx=Z,\quad Ju=v,\quad Jy=S.
\]
This is the real group underlying $M^6(c)$ of de Andr\'es et al.~\cite{AFLM}, described in~\cite[Example~3.1]{FMS}, with Lie algebra $\mathfrak b_6$ in~\cite[Theorem~4.1 and Remark~4.3]{FPbal}. The restriction of $D$ to $\Span\{x,Z,u,v\}$ commutes with $J$, so $J$ is integrable. For $\aaa=\Span\{x,y,u,v\}$ we have $T=0$, $\sigma=1$ and $\delta=0$.

At $t_0=\log\lambda$, use~\eqref{eq:pairbasis} for $(x,u)$ and $(Z,v)$ and retain $y$. In this basis $e^{t_0D}$ has matrix $K\oplus K\oplus(1)$. The resulting compact quotient has universal cover $\mathbb C^3$. This is the quadratic case of~\cite[Remark~7.3]{ABJordan}, also a torus suspension as in~\cite[Section~3]{CT}. The fixed line $\R y$ gives $b_1=2$ by~\eqref{eq:torusbfirst}, in agreement with~\cite[Corollary~5.7]{ACpoly}.
\end{example}

\begin{example}\label{ex:resonance}
In~\eqref{eq:introhalf} take $\sigma=1$, $Jx=Z$, $Jy=S$ and $W=W_+\oplus W_-$, where $W_\pm$ are complex lines. Set
\[
 L|_{W_+}=I,\qquad L|_{W_-}=-I,\qquad 0\ne s\in W_+.
\]
Take $\aaa=\Span\{x,y\}\oplus W$. Since $W$ is central in $\nn$ and $L$ is complex linear with zero real trace, these brackets define a unimodular Lie algebra with integrable $J$. At $t_0=\log\lambda$ the hyperbolic block has trace $3$ and $e^{t_0L}$ is conjugate to $K\oplus K$. Nevertheless,
\[
 [s]\ne0\quad\text{in}\quad W/(L-I)W=W/W_- .
\]
Thus Theorem~\ref{thm:mainhalf} excludes a lattice. For the $J$-invariant ideal $\Span\{x,Z\}\oplus W$, Proposition~\ref{prop:changeideal} gives $H=W$, $\sigma'=-1$ and $w=s$. The same obstruction is $w\notin\im(L+\sigma'I)$ in Theorem~\ref{thm:invone}.
\end{example}

\begin{example}\label{ex:d8}
In real dimension eight take $Jx=Z$, $Jy=S$, $Je_i=f_i$ for $i=1,2$ and the nonzero brackets
\[
\begin{gathered}
 [Z,y]=e_1,\quad [S,x]=-x,\quad [S,Z]=-Z-f_1,\quad [S,y]=y,\\
 [S,e_2]=\tfrac12e_2,\qquad [S,f_2]=\tfrac12f_2 .
\end{gathered}
\]
The action of $S$ is a trace-free derivation of $\nn$ since it preserves the bracket $[Z,y]=e_1$ and $f_1$ is central in $\nn$. It commutes with $J$ on $W=\Span\{e_1,f_1,e_2,f_2\}$, and $N_J(x,y)=Z+f_1-Je_1-Jx=0$. Hence $J$ is integrable. For $\aaa=W\oplus\Span\{x,y\}$ we have $b=c=0$ and $\delta=1$, but $Ty=e_1$ and $T$ vanishes on $W\oplus\R x$. Thus $\rank T=1$, and Proposition~\ref{prop:degone} excludes a lattice even in dimension eight.
\end{example}

\begin{example}\label{ex:deg8nonzero}
We now give an explicit lattice attaining the bound in Theorem~\ref{thm:sharp8}. Take $D$, $J$ and $\aaa$ from~\eqref{eq:sharpD}--\eqref{eq:sharpJ}. Here $\delta=\log\rho>0$ and $T=0$, so the rank-one obstruction of Example~\ref{ex:d8} is absent. The time-one action $F=e^D$ replaces the fixed line of Example~\ref{ex:d6} by the cubic block of Example~\ref{ex:invzero}. For a related use of a common period see~\cite[Example~8.2]{ABMLCP}.

On $\Span\{x,Z,u,v\}$ apply~\eqref{eq:pairbasis} to $(x,u)$ and $(Z,v)$, since $e^\sigma=\lambda$. On $\Span\{y,p_1,q_1\}\simeq\R\oplus\mathbb C$, the map $F$ acts by $(r,z)\mapsto(\rho r,\beta z)$. For $b_0=y+p_1$ the vectors $b_0,Fb_0,F^2b_0$ are independent, since any real polynomial of degree at most two annihilating $b_0$ under $F$ would vanish at $\rho,\beta,\bar\beta$. Also $F^3b_0=b_0+Fb_0$. Thus in the basis
\[
 (U_{x,u},V_{x,u},U_{Z,v},V_{Z,v},b_0,Fb_0,F^2b_0)
\]
the matrix of $F$ is $K\oplus K\oplus K_{\rm cub}\in\mathrm{SL}(7,\Z)$. The integral span $\Lambda$ of this basis satisfies $F\Lambda=\Lambda$, so Lemma~\ref{lem:semidirect} gives a cocompact lattice $\Gamma=\Z\ltimes_F\Lambda$. By Theorem~\ref{thm:complexcover} and~\eqref{eq:torusbfirst},
\[
 \widetilde{\Gamma\backslash G}\simeq_{\mathrm{hol}}\mathbb H\times\mathbb C^3,
 \qquad b_1(\Gamma\backslash G)=1,
\]
since $F$ has no eigenvalue one.

In $\chi_F(z)=(z^2-3z+1)^2(z^3-z-1)$ the non-real roots $\beta,\bar\beta$ both have odd multiplicity. Thus the cubic factor can carry $\rho\ne1$, whereas the remaining factor in Proposition~\ref{prop:deg6} is linear and forces $e^{t_0\delta}=1$. The additional real roots $\lambda^{\pm1}$ exclude a type~I matrix in the sense of Endo and Pajitnov~\cite[Section~1.1]{EPInoue}. Since $\Lambda$ splits along the two blocks, projection along the $J$-invariant ideal $\Span\{x,Z,u,v\}$ gives a holomorphic torus bundle over the Inoue surface of Example~\ref{ex:invzero}. As $J$ sends $(U_{x,u},V_{x,u})$ to $(U_{Z,v},V_{Z,v})$, the fiber is $\mathbb C^2/\Z[i]^2$ with monodromy $K$. This automorphism fixes the origin and has eigenvalue $\lambda>1$, so it preserves no Hermitian metric. In particular, it fails the K\"ahler isometry hypothesis of Brienza and Fino~\cite[Theorem~3.3]{BFmapping}.
\end{example}

\vspace{0.5cm}

\begingroup
\hypersetup{linkcolor=blue,citecolor=blue,urlcolor=blue}
\appendix
\section{The case when $\g/\aaa$ is abelian}\label{app:abelianquotient}

In this appendix, \(G\) will be a simply-connected real Lie group of dimension \(2n\), \(J\) is a left-invariant complex structure, and \(\aaa\subset\g\) is an abelian ideal of real codimension two. We assume
\[
 [\g,\g]\subseteq\aaa,
 \qquad\text{or equivalently,}\qquad \g/\aaa\,{\cong}\,\R^2.
\]
A cocompact lattice $\Gamma$ is assumed only when stated. We retain $\nn$ for the nilradical, $N=\exp\nn$, and $\Lambda=\Gamma\cap N$ whenever $\Gamma$ exists. Then $M=\Gamma\backslash G$ and $\widetilde M\simeq(G,J)$. In the split-extension criterion, $\nn=\aaa$, $m=\dim_{\R}\aaa$, and $P\in\mathrm{GL}(m,\R)$ is a basis matrix for a lattice in the identified real space $\aaa=\R^m$. We establish the structure equations, determine the universal cover when \(J\aaa=\aaa\), recall the lattice criterion for split extensions from Kanda~\cite[Proposition~2.6]{KandaOT} in the case $\nn=\aaa$, and examine the Oeljeklaus--Toma examples of type $(2,1)$ with $J\aaa\ne\aaa$.

Choose \({Q_{1}},{Q_{2}}\in\g\) whose classes form a basis of \(\g/\aaa\), and set
\[
 R_1=\ad_{{Q_{1}}}|_{\aaa},\qquad
 R_2=\ad_{{Q_{2}}}|_{\aaa},\qquad {h}=[{Q_{1}},{Q_{2}}]\in\aaa,
\]
where \(R_1,R_2\) are real endomorphisms of \(\aaa\). All brackets are determined by
\[
 [{Q_{1}},u]=R_1u,\quad [{Q_{2}},u]=R_2u,\quad
 [{Q_{1}},{Q_{2}}]={h},\quad [u,v]=0\qquad(u,v\in\aaa).
\]
The Jacobi identity on \({Q_{1}},{Q_{2}},u\) is
\[
 [R_1,R_2]=0.
\]
Conversely, $[R_1,R_2]=0$ suffices for Jacobi: triples $(Q_j,u,v)$ and $(u,v,w)$, with $u,v,w\in\aaa$, satisfy Jacobi because $\aaa$ is abelian and $R_j(\aaa)\subseteq\aaa$; triples containing two equal vectors satisfy Jacobi by skew-symmetry. The trace of \(\ad_{{Q_{j}}}\) is \(\tr_{\R}R_j\), while \(\tr(\ad_u)=0\) for \(u\in\aaa\), hence
\[
 \g\text{ is unimodular}
 \quad\Longleftrightarrow\quad
 \tr_{\R}R_1=\tr_{\R}R_2=0.
\]
The commutator algebra is abelian, so \(\g\) is solvable. Since \(\aaa\) is a nilpotent ideal, its nilradical satisfies
\[
 \aaa\subseteq\nn,\qquad
 \dim_{\R}\nn\in\{2n-2,2n-1,2n\}.
\]
Thus the nilradical can have codimension two, codimension one, or zero. The relation \([C,T]=-\sigma T\) with \(\sigma\ne0\), used in Proposition~\ref{prop:nilradical}, is replaced here by a commutation relation. In particular, that proof of nilpotency and the subsequent
rank obstruction do not apply to \(R_1,R_2\).

We next determine the universal cover in the case $J\aaa=\aaa$. Choose $Q_2=JQ_1$ and write \(J_{\aaa}=J|_{\aaa}\). Substituting \({Q_{1}},u\) into the Nijenhuis identity gives
\[
 [R_2,J_{\aaa}]=R_1+J_{\aaa}R_1J_{\aaa}.
\]
Together with \([R_1,R_2]=0\), this is sufficient for the bracket and complex structure above, for any \({h}\in\aaa\). Indeed, the Nijenhuis tensor satisfies $N_J(u,v)=0$ for $u,v\in\aaa$ and $N_J(Q_1,Q_2)=N_J(Q_1,JQ_1)=0$. For $u\in\aaa$, the identity $N_J(Q_2,u)=-JN_J(Q_1,u)$ gives zero as well. By bilinearity and skew-symmetry, therefore $N_J$ vanishes on $\g\times\g$.
\begin{proposition}\label{prop:appinvariantcover}
If \(\g/\aaa\) is abelian and \(J\aaa=\aaa\), then
\((G,J)\,{\simeq}\,\mathbb C^n\).
\end{proposition}
\begin{proof}
The abelian ideal $\aaa$ lies in the nilradical. Since the exponential map of the simply-connected nilradical is a diffeomorphism, $H_{\aaa}=\exp\aaa$ is closed and simply-connected. The quotient $G/H_{\aaa}$ is a simply-connected abelian group of real dimension two. Its induced left-invariant complex structure identifies it with $\mathbb C$. Applying Lemma~\ref{lem:affinebundle} with $V=\aaa$ over this contractible Stein base gives $G\simeq\mathbb C\times\mathbb C^{n-1}$.
\end{proof}

For comparison, Kanda~\cite[Theorem~1.2]{KandaStein} gives a solvmanifold whose universal cover is not Stein. In that construction the natural abelian ideal $\mathbb C^2$ has abelian quotient but is not preserved by the chosen complex structure. In fact, in Kanda's notation $JX=-X'-2T'$ has a component outside that ideal. Thus this ideal satisfies neither the hypotheses of Proposition~\ref{prop:appinvariantcover} nor those of Theorem~\ref{thm:complexcover}.

\begin{example}
For \(n\ge3\), let \(\mathfrak l\) be the complex Lie algebra with complex basis \({f}_0,\ldots,{f}_{n-1}\) and brackets
\[
 [{f}_0,{f}_j]={f}_{j+1}\quad(1\le j\le n-2),
\]
all other brackets between basis vectors being zero up to skew-symmetry. Take \(\g\) to be its underlying real Lie algebra, \(J\) multiplication by \(\sqrt{-1}\), and \(\aaa=\operatorname{span}_{\mathbb C} \{{f}_1,\ldots,{f}_{n-1}\}\). Then \(\aaa\) is a \(J\)-invariant abelian ideal of real codimension two, and \(\g/\aaa\) is abelian. The algebra \(\g\) is nilpotent, and the real basis
\({f}_0,\sqrt{-1}{f}_0,\ldots,{f}_{n-1},\sqrt{-1}{f}_{n-1}\) has integral structure constants. Mal'cev's criterion, Proposition~\ref{prop:standard}(i), supplies a cocompact lattice in its simply-connected group. In this example,
\[
 \nn=\g,\qquad
 \rank_{\R}(\ad_{{f}_0}|_{\aaa})=2(n-2).
\]
By Proposition~\ref{prop:appinvariantcover}, we have \(\widetilde M\,{\simeq}\,\mathbb C^n\). Thus compactness in the abelian-quotient case permits arbitrarily large ranks of restrictions of adjoint maps to the chosen ideal.
\end{example}

We now assume $h=0$ and $\nn=\aaa$. Write \({m}=\dim_{\R}\aaa=2n-2\), identify \(\aaa\) with \(\R^{m}\), and put
\[
 G=\R^2\ltimes_{{\rho}}\R^{m},\qquad
 {\rho}(t)=\exp(t_1R_1+t_2R_2),\quad t=(t_1,t_2)\in\R^2.
\]
The commuting endomorphisms $R_1,R_2$ define the group homomorphism $\rho:\R^2\to\mathrm{GL}(m,\R)$.

The necessity in Proposition~\ref{prop:apptwoperiods} is the special case of a result of Kanda~\cite[Proposition~2.6]{KandaOT} for a two-dimensional base. Kanda obtains a single change of basis for all elements of the projected lattice and constructs a split lattice in $G$. His change-of-basis matrix is $P^{-1}$ in our notation. Since $\rho$ is a homomorphism, it suffices to test a basis of the projected lattice. We recall the argument and give the converse explicitly. An earlier simultaneous integrality result for a more restricted class of solvable groups is due to Yamakawa and Tsuchiya~\cite[Lemma~2.3]{TY01}.

\begin{proposition}\label{prop:apptwoperiods}
Assume that \(\R^{m}\) is the nilradical of \(G\). Then \(G\) admits a cocompact lattice if and only if there exist linearly independent vectors \(t^{(1)},t^{(2)}\in\R^2\) and a single matrix \(P\in\mathrm{GL}({m},\R)\) such that
\[
 P^{-1}{\rho}(t^{(j)})P\in\mathrm{SL}({m},\Z),\qquad j=1,2.
\]
\end{proposition}
\begin{proof}
If \(\Gamma\) is a cocompact lattice, the nilradical lattice theorem gives a lattice \(\Lambda=\Gamma\cap\R^{m}\) and a rank-two lattice
in \(G/\R^{m}=\R^2\)~\cite[Theorem~3.4]{Bock}. Choose a basis \(t^{(1)},t^{(2)}\) of this projected lattice. Conjugation by a lift of \(t^{(j)}\) acts on \(\R^{m}\) as \({\rho}(t^{(j)})\), since the normal subgroup is abelian. In a basis \(P\) of \(\Lambda\), both maps $\rho(t^{(1)})$ and $\rho(t^{(2)})$ are represented by integer matrices and are lattice automorphisms. Their determinants are positive, hence equal to one.

Conversely, let \(L_0=\Z t^{(1)}+\Z t^{(2)}\) and \(\Lambda=P\Z^{m}\). The conditions $P^{-1}\rho(t^{(j)})P\in\mathrm{SL}(m,\Z)$ for $j=1,2$ imply \({\rho}(t)\Lambda=\Lambda\) for every \(t\in L_0\). Thus \(L_0\ltimes_{{\rho}}\Lambda\) is discrete. Define the compact sets
\[
 Q=\{s_1t^{(1)}+s_2t^{(2)}:0\le s_1,s_2\le1\},
 \qquad P_\Lambda=P[0,1]^m.
\]
Every class modulo $L_0$ has a representative in $Q$, and every class modulo $\Lambda$ has a representative in $P_\Lambda$. For $(t,x)\in G$, choose $\ell\in L_0$ such that $t-\ell\in Q$, and then choose $\lambda\in\Lambda$ such that $\rho(-\ell)x-\lambda\in P_\Lambda$. Left multiplication first by $(-\ell,0)$ and then by $(0,-\lambda)$ gives
\[
 (0,-\lambda)(-\ell,0)(t,x)
 =\bigl(t-\ell,\rho(-\ell)x-\lambda\bigr)\in Q\times P_\Lambda.
\]
Both multipliers belong to $L_0\ltimes_\rho\Lambda$. Hence the quotient projection maps the compact set $Q\times P_\Lambda$ onto $(L_0\ltimes_\rho\Lambda)\backslash G$, proving that the quotient is compact.
\end{proof}

Both linear maps $\rho(t^{(1)})$ and $\rho(t^{(2)})$ preserve the same lattice $\Lambda=P\Z^m$:
\[
 \rho(t^{(j)})(P\Z^m)=P\Z^m,\qquad j=1,2.
\]
Thus the criterion requires one matrix $P$ for both maps; separate invariant lattices for the two maps do not suffice. If \(\nn\) strictly contains \(\aaa\), the nilradical lattice theorem alone does not assert that \(\Gamma\cap\exp\aaa\) is a lattice. If \({h}\ne0\), the extension also includes the bracket \({h}\). These possibilities require hypotheses beyond those of Proposition~\ref{prop:apptwoperiods}.

We apply the preceding criterion to the Oeljeklaus--Toma construction~\cite{OTappendix} of type $(2,1)$. We follow Kasuya's solvmanifold realization~\cite[Section 6]{KasuyaOT}, also stated by Kanda~\cite[Theorem~1.2]{KandaOT}. Our aim is to identify the codimension-two ideal and compare the universal cover with those in Theorem~\ref{thm:complexcover}.

Let \({\mathbb K}\) be a number field with two real embeddings \(\sigma_1,\sigma_2\) and one conjugate pair of complex embeddings \(\sigma_3,\overline{\sigma}_3\). We take the field $\mathbb K=\Q(\theta)$ used by Angella-Otiman-Tardini~\cite[p.~26, example following Remark 4.4]{AOT18}, where $\theta$ is a root of $X^4-X-1$. As in their example, reduction modulo two proves irreducibility. The reduction has no linear factor and is not divisible by the only monic irreducible quadratic $X^2+X+1$. Over $\R$ the derivative $4X^3-1$ has exactly one zero. At this critical point the polynomial is negative, and its limits at both ends of the real axis are positive infinity. Thus it has exactly two real roots.

Let \(\mathcal O_{\mathbb K}\) be the ring of integers and let \({\mathbb U}\) be its group of units positive under both real embeddings. By Dirichlet's unit theorem, \({\mathbb U}{\cong}\Z^2\). Choose generators \(\varepsilon_1,\varepsilon_2\) and set
\[
 t^{(j)}=(\log\sigma_1(\varepsilon_j),
          \log\sigma_2(\varepsilon_j))\in\R^2,\qquad j=1,2.
\]
These vectors span a lattice in \(\R^2\): the logarithmic image is a lattice in the plane \(s_1+s_2+s_3=0\), where the third coordinate is \(2\log|\sigma_3(\varepsilon)|\), and projection onto the first two coordinates is an isomorphism. This is the admissibility condition in the construction of Oeljeklaus--Toma \cite{OTappendix}.

Choose a real-linear map \(\psi:\R^2\to\mathbb C\) satisfying
\[
 \exp\psi(t^{(j)})=\sigma_3(\varepsilon_j),\qquad j=1,2.
\]
As in Kanda~\cite[Lemma~3.5]{KandaOT}, choose a complex logarithm of each $\sigma_3(\varepsilon_j)$ and extend the resulting values on the basis $t^{(1)},t^{(2)}$ by real linearity. On \(\R^2\oplus\mathbb C\), define
\[
 {\rho}_{\mathbb K}(t)(x_1,x_2,z)
       =(e^{t_1}x_1,e^{t_2}x_2,e^{\psi(t)}z),
 \qquad
 G_{\mathbb K}=\R^2\ltimes_{{\rho}_{\mathbb K}}(\R^2\oplus\mathbb C).
\]
The embedding
\[
 \iota:\mathcal O_{\mathbb K}\longrightarrow\R^2\oplus\mathbb C,\qquad
 a\longmapsto(\sigma_1(a),\sigma_2(a),\sigma_3(a))
\]
has lattice image. Multiplication by \(\varepsilon_j\) corresponds to \({\rho}_{\mathbb K}(t^{(j)})\) and preserves this lattice. Therefore
\[
 \Gamma_{\mathbb K}=(\Z t^{(1)}+\Z t^{(2)})
              \ltimes_{{\rho}_{\mathbb K}}\iota(\mathcal O_{\mathbb K})
\]
is a cocompact lattice by the sufficiency argument of Proposition~\ref{prop:apptwoperiods}. This is the image of $\mathbb U\ltimes\mathcal O_{\mathbb K}$ under the embedding in~\cite[Lemma~3.6]{KandaOT}.

The map
\[
 \Phi:G_{\mathbb K}\longrightarrow\mathbb H^2\times\mathbb C,\qquad
 \Phi(t,x_1,x_2,z)=(x_1+\sqrt{-1}e^{t_1},\,x_2+\sqrt{-1}e^{t_2},\,z)
\]
is a diffeomorphism. In our coordinates $\Phi$ is the inverse of the map in Kanda~\cite[Proposition~3.7]{KandaOT}. Left multiplication by
\((s,a_1,a_2,b)\in G_{\mathbb K}\) becomes
\[
 (w_1,w_2,z)\longmapsto
 (a_1+e^{s_1}w_1,\ a_2+e^{s_2}w_2,\ b+e^{\psi(s)}z),
\]
which is holomorphic. Pulling back the product complex structure therefore gives a left-invariant integrable \(J\) on \(G_{\mathbb K}\). If \({T_{j}}\) and \({X_{j}}\) denote the tangent vectors at the identity in the \(t_j\) and \(x_j\) directions, respectively, then \(J{X_{j}}={T_{j}}\). The translation ideal
\[
 \aaa=\R {X_{1}}\oplus\R {X_{2}}\oplus\mathbb C
\]
is abelian of real codimension two, \(\g_{\mathbb K}/\aaa\ {\cong}\ \R^2\), and \(J\aaa\ne\aaa\). This ideal is the nilradical of $\g_{\mathbb K}$ by~\cite[Lemma~3.9]{KandaOT}. The compact quotient is the Oeljeklaus--Toma manifold of type \((2,1)\) \cite{OTappendix}, and
\[
 \widetilde{\Gamma_{\mathbb K}\backslash G_{\mathbb K}}
 \ {\simeq}\ \mathbb H^2\times\mathbb C
 \ {\simeq}\ \mathbb D^2\times\mathbb C.
\]
For each $n\ge3$, taking the product with a complex torus of dimension $n-3$ gives a compact quotient with an abelian ideal of real codimension two, abelian quotient algebra, and universal cover $\mathbb D^2\times\mathbb C^{n-2}$.

These covers are distinct from the two types in Theorem~\ref{thm:complexcover}. Every bounded holomorphic function on \(\mathbb D^k\times\mathbb C^{n-k}\) is independent of the \(\mathbb C^{n-k}\)-coordinate, by Liouville's theorem.
The coordinate functions on \(\mathbb D^k\) are bounded and have independent differentials. Hence the common kernel of the differentials of all bounded holomorphic functions has complex dimension \(n-k\) at every point. This dimension is a biholomorphic invariant and distinguishes \(k=0,1,2\). Thus the non-abelian-quotient hypothesis in the main universal-cover theorem is essential.
\endgroup

\vspace{0.3cm}

\noindent\textbf{Generative AI disclosure.}
The authors used ChatGPT as an assisting tool in the
development of the paper. The authors take full responsibility for the contents of the paper.

\vspace{0.3cm}

\noindent\textbf{Declaration on competing interests.}
All authors declare that there are no competing interests for this article.

\vspace{0.3cm}

\noindent\textbf{Acknowledgments.} The authors would like to express their gratitude to Hisashi Kasuya for his valuable comments and suggestions.


\begin{thebibliography}{99}

\bibitem{AABRW} A. Andrada, R. M. Arroyo, M. L. Barberis, S. Rollenske and K. Wehler, Almost abelian complex nilmanifolds, \emph{Rev. Mat. Complut.} (2026).


\bibitem{ABJordan} A. Andrada and M. L. Barberis, Applications of the quaternionic Jordan form to hypercomplex geometry, \emph{J. Algebra} \textbf{664} (2025), 73--122.

\bibitem{ACpoly} A. Andrada and V. Chaves, Betti and Hodge numbers of solvmanifolds arising from integer polynomials, preprint (2026), arXiv:2606.06220v2.

\bibitem{ABMLCP} A. Andrada, V. del Barco and A. Moroianu, Locally conformally product structures on solvmanifolds, \emph{Ann. Mat. Pura Appl.} (4) \textbf{203} (2024), 2425--2456.


\bibitem{AO18} A. Andrada and M. Origlia, Lattices in almost abelian Lie groups with locally conformal K\"ahler or symplectic structures, \emph{Manuscripta Math.} \textbf{155} (2018), 389--417.

\bibitem{AO} A. Andrada and M. Origlia, Vaisman solvmanifolds and relations with other geometric structures, \emph{Asian J. Math.} \textbf{24} (2020), no. 1, 117--146.


\bibitem{AOT18} D. Angella, A. Otiman and N. Tardini, Cohomologies of locally conformally symplectic manifolds and solvmanifolds, \emph{Ann. Global Anal. Geom.} \textbf{53} (2018), 67--96.

\bibitem{ABDGHeig} R. M. Arroyo, M. L. Barberis, V. S. Diaz, Y. Godoy and I. Hern\'andez, Classification of almost abelian Lie groups admitting left-invariant complex or symplectic structures, \emph{J. Geom. Anal.} \textbf{35} (2025), Paper No.~331.

\bibitem{Bock} C. Bock, On low-dimensional solvmanifolds, \emph{Asian J. Math.} \textbf{20} (2016), no.~2, 199--262.

\bibitem{BFmapping} B. Brienza and A. Fino, Generalized K\"ahler manifolds via mapping tori, \emph{J. Symplectic Geom.} \textbf{23} (2025), 385--422.

\bibitem{CZ} K. Cao and F. Zheng, Fino--Vezzoni conjecture on Lie algebras with abelian ideals of codimension two, \emph{Math. Z.} \textbf{307} (2024), Paper No. 31.

\bibitem{CT} A. Cattaneo and A. Tomassini, $\partial\bar\partial$-lemma and $p$-K\"ahler structures on families of solvmanifolds, \emph{Math. Z.} \textbf{308} (2024), Paper No. 56.

\bibitem{AFLM} L. C. de Andr\'es, M. Fern\'andez, M. de Le\'on and J. J. Menc\'ia, Some six-dimensional compact symplectic and complex solvmanifolds, \emph{Rend. Mat. Appl.} (7) \textbf{12} (1992), 59--67.

\bibitem{EPInoue} H. Endo and A. Pajitnov, On the generalization of Inoue manifolds, \emph{Proc. Int. Geom. Cent.} \textbf{13} (2020), no.~4, 24--39.

\bibitem{FMS} M. Fern\'andez, V. Mu\~noz and J. A. Santisteban, Cohomologically K\"ahler manifolds with no K\"ahler metrics, \emph{Int. J. Math. Math. Sci.} \textbf{2003} (2003), no.~52, 3315--3325.


\bibitem{FGVsusp} A. Fino, G. Grantcharov and M. Verbitsky, Special Hermitian structures on suspensions, \emph{Math. Ann.} \textbf{392} (2025), 1099--1118.

\bibitem{FPGK} A. Fino and F. Paradiso, Generalized K\"ahler almost abelian Lie groups, \emph{Ann. Mat. Pura Appl.} (4) \textbf{200} (2021), 1781--1812.

\bibitem{FP22} A. Fino and F. Paradiso, Hermitian structures on a class of almost nilpotent solvmanifolds, \emph{J. Algebra} \textbf{609} (2022), 861--925.


\bibitem{FPbal} A. Fino and F. Paradiso, Balanced Hermitian structures on almost abelian Lie algebras, \emph{J. Pure Appl. Algebra} \textbf{227} (2023), no. 2, Paper No. 107186.

\bibitem{FP25} A. Fino and F. Paradiso, Hermitian structures on six-dimensional almost nilpotent solvmanifolds, \emph{Math. Z.} \textbf{310} (2025), Paper No. 27.

\bibitem{FLcover}{ F. Forstneri\v{c} and F. L\'arusson, Survey of Oka theory, \emph{New York J. Math.} \textbf{17a} (2011), 11--38.}

\bibitem{FSshear} M. Freibert and A. Swann, Two-step solvable SKT shears, \emph{Math. Z.} \textbf{299} (2021), 1703--1739.

\bibitem{FScompat} M. Freibert and A. Swann, Compatibility of balanced and SKT metrics on two-step solvable Lie groups, \emph{Transform. Groups} \textbf{30} (2025), 235--265.


\bibitem{Ghorbel11} A. Ghorbel, Harmonic analysis in one-parameter metabelian nilmanifolds, \emph{SIGMA} \textbf{7} (2011), Paper 021, 16 pp.

\bibitem{GrauertCover} H. Grauert, Analytische Faserungen \"uber holomorph-vollst\"andigen R\"aumen, \emph{Math. Ann.} \textbf{135} (1958), 263--273.

\bibitem{GZ} Y. Guo and F. Zheng, Hermitian geometry of Lie algebras with abelian ideals of codimension 2, \emph{Math. Z.} \textbf{304} (2023), Paper No. 51.


\bibitem{Ham08} H. Hamrouni, Discrete cocompact subgroups of the generic filiform nilpotent Lie groups, \emph{J. Lie Theory} \textbf{18} (2008), no.~1, 1--16.

\bibitem{HasegawaComplex} K. Hasegawa, Complex and K\"ahler structures on compact solvmanifolds, \emph{J. Symplectic Geom.} \textbf{3} (2005), no. 4, 749--767.

\bibitem{Hasegawa} K. Hasegawa, A note on compact solvmanifolds with K\"ahler structures, \emph{Osaka J. Math.} \textbf{43} (2006), no. 1, 131--135.


\bibitem{HKhom} K. Hasegawa and Y. Kamishima, Locally conformally K\"ahler structures on homogeneous spaces, in \emph{Geometry and Analysis on Manifolds}, Progr. Math. \textbf{308} (2015), 353--372.

\bibitem{Hasegawa26} K. Hasegawa, S. Rollenske, L. Sillari, A. Tomassini, and K. Wehler, Biholomorphism type of left-invariant complex structures on nilpotent Lie groups, arXiv: 2606.31448

\bibitem{Hatcher} A. Hatcher, \emph{Algebraic Topology}, Cambridge University Press, Cambridge, 2002.


\bibitem{IY} Y. Ilyashenko and S. Yakovenko, \emph{Lectures on Analytic Differential Equations}, Graduate Studies in Mathematics \textbf{86}, American Mathematical Society, Providence, RI, 2008.

\bibitem{KandaOT} S. Kanda, A characterization of Oeljeklaus--Toma manifolds in locally conformally K\"ahler geometry, \emph{Trans. Amer. Math. Soc.} \textbf{379} (2026), no.~11, 7757--7787.

\bibitem{KandaStein} S. Kanda, A solvmanifold with a left-invariant complex structure whose universal cover is not Stein, preprint (2026), arXiv:2607.07059v1.

\bibitem{KasuyaOT} H. Kasuya, Vaisman metrics on solvmanifolds and Oeljeklaus--Toma manifolds, \emph{Bull. Lond. Math. Soc.} \textbf{45} (2013), no.~1, 15--26.

\bibitem{LZ} Y. Li and F. Zheng, The Fino--Vezzoni conjecture in Hermitian geometry (in Chinese), \emph{Sci. Sin. Math.} \textbf{54} (2024), no. 10, 1603--1614.

\bibitem{Nomizu} K. Nomizu, On the cohomology of compact homogeneous spaces of nilpotent Lie groups, \emph{Ann. of Math.} (2) \textbf{59} (1954), no. 3, 531--538.

\bibitem{OTappendix} K. Oeljeklaus and M. Toma, Non-K\"ahler compact complex manifolds associated to number fields, \emph{Ann. Inst. Fourier (Grenoble)} \textbf{55} (2005), no.~1, 161--171.

\bibitem{Petcu} D. Petcu, A generalization of Inoue surfaces $S^+$, \emph{Ann. Mat. Pura Appl.} \textbf{204} (2025), 943--960.

\bibitem{Ragh} M. S. Raghunathan, \emph{Discrete Subgroups of Lie Groups}, Ergebnisse der Mathematik und ihrer Grenzgebiete, vol. 68, Springer-Verlag, 1972.

\bibitem{VYZ} L. Vezzoni, B. Yang, and F. Zheng, \emph{Lie groups with flat Gauduchon connections}, Math. Zeit. \textbf{293} (2019), Issue 1-2, 597--608.


\bibitem{TY01} A. Yamakawa and N. Tsuchiya, Codimension one locally free actions of solvable Lie groups, \emph{Tohoku Math. J.} (2) \textbf{53} (2001), no.~2, 241--263.

\end{thebibliography}
\end{document}